\documentclass[11pt,a4paper]{article}
\usepackage[T1]{fontenc}
\usepackage[utf8]{inputenc}
\usepackage{lmodern}
\usepackage[margin=1in]{geometry}
\usepackage{amsmath,amssymb,amsthm,mathtools}
\usepackage{enumitem}
\setlist[enumerate]{topsep=3pt,itemsep=0pt,parsep=0pt}
\usepackage{booktabs}
\usepackage{microtype}
\usepackage{xcolor}

\usepackage[hidelinks]{hyperref}
\hypersetup{
 pdftitle={Directed girth in bipartite digraphs},
 pdfauthor={Jiangdong Ai, Gregory Gutin, Yiming Hao and Xiangzhou Liu},
 pdfkeywords={Caccetta-Haggkvist conjecture, bipartite digraphs, directed girth, minimum out-degree, short directed cycles}
}

\theoremstyle{plain}
\newtheorem{theorem}{Theorem}[section]
\newtheorem{lemma}[theorem]{Lemma}
\newtheorem{proposition}[theorem]{Proposition}
\newtheorem{corollary}[theorem]{Corollary}
\newtheorem{conjecture}[theorem]{Conjecture}
\newtheorem{claim}{Claim}[theorem]

\newcommand{\eps}{\varepsilon}
\newcommand{\mass}[1]{\lVert #1\rVert}
\newcommand{\dist}{\operatorname{dist}}
\newcommand{\cB}{\mathcal{B}}
\newcommand{\cU}{\mathcal{U}}
\newcommand{\cV}{\mathcal{V}}
\newcommand{\dm}{\,d\mu}

\title{Directed girth in bipartite digraphs}

\author{Jiangdong Ai\thanks{School of Mathematical Sciences and LPMC, Nankai University, Tianjin 300071, China. {\tt jd@nankai.edu.cn}. Funded by the National Natural Science Foundation of China (No.12522117, No.12401456), the Natural Science Foundation of Tianjin (No.24JCQNJC01960) and Fundamental and Interdisciplinary Disciplines Breakthrough Plan of the Ministry of Education of China (JYB2025XDXM207).}
\and Gregory Gutin\thanks{Department of Computing, Security and Mathematics, Royal Holloway, University of London, Egham, Surrey TW20 0EX, UK. {\tt g.gutin@rhul.ac.uk}.}
\and Yiming Hao\thanks{School of Mathematical Sciences and LPMC, Nankai University, Tianjin 300071, China. {\tt 1120230031@mail.nankai.edu.cn}.}
\and Xiangzhou Liu\thanks{School of Mathematical Sciences and LPMC, Nankai University, Tianjin 300071, China. {\tt i19991210@163.com}.}}

\date{}

\begin{document}

\maketitle

\begin{abstract}
The Caccetta--H\"aggkvist conjecture states that every digraph of order $n$ with minimum out-degree at least $d\ge 1$ contains a directed cycle of length at most $\lceil n/d\rceil$. A digraph is bipartite if its underlying graph is bipartite. We give an independent proof that every bipartite digraph $D$ of order $n$ with minimum out-degree at least $d\ge 1$ satisfies $n\ge g(D)\,d$, where $g(D)$ is the length of a shortest directed cycle of $D$. This bound also follows from a stronger result obtained earlier by Bo Ning. No assumption is made on the orders of the two parts, and the bound is attained for every even value of $g(D)$. Hence the Caccetta--H\"aggkvist conjecture holds for all bipartite digraphs. This confirms a conjecture of Seymour and Spirkl on bipartite digraphs with two parts of equal order. Our proof uses a weighted counterexample of minimum order. We project two steps onto one part and bound the mass of the projection by an order estimate for digraphs of given girth, which we prove by counting the walks that return to the first few distance layers. We then compare the surpluses and the deficits of the distance layers at two complementary radii, and count pairs of vertices after excluding a set of endpoints.

\noindent\textbf{Keywords:} Caccetta--H\"aggkvist conjecture; bipartite digraphs; directed girth; minimum out-degree; short directed cycles.

\noindent\textbf{MSC (2020):} 05C20, 05C35, 05C38.
\end{abstract}

\section{Introduction}\label{sec:intro}

All digraphs in this paper are finite and nonempty, and have neither loops nor parallel arcs; a pair of opposite arcs is allowed. Paths, walks and cycles are always directed. The \emph{girth} $g(D)$ of a digraph $D$ is the length of a shortest cycle of $D$, and $g(D)=\infty$ if $D$ has no cycle. We write $\delta^+(D)$ for the minimum out-degree of $D$. The following conjecture of Caccetta and H\"aggkvist \cite{CH} from 1978 is one of the best known open problems on digraphs; see the survey of Sullivan \cite{Su}.

\begin{conjecture}\label{conj:CH}
Every digraph $D$ of order $n$ with $\delta^+(D)\ge d\ge 1$ satisfies $g(D)\le\lceil n/d\rceil$.
\end{conjecture}

Conjecture~\ref{conj:CH} was proved for $d=2$ by Caccetta and H\"aggkvist \cite{CH}, for $d=3$ by Hamidoune \cite{Ha}, and for $d=4$ and $d=5$ by Ho\`ang and Reed \cite{HR}, and Shen \cite{Sh00} proved it for all $n\ge 2d^2-3d+1$. An \emph{oriented graph} is a digraph without opposite arcs; Hladk\'y, Kr\'al' and Norin \cite{HKN} proved that every oriented graph of order $n$ with minimum out-degree at least $0.3465n$ contains a cycle of length three. Chv\'atal and Szemer\'edi \cite{CS} proved that every digraph of order $n$ with minimum out-degree at least $d$ satisfies $g(D)\le 2n/(d+1)$, and also $g(D)\le n/d+2500$. The additive term was reduced to $304$ by Nishimura \cite{Ni} and to $73$ by Shen \cite{Sh02}. In two recent preprints, Liu \cite{Liu} gives the bound $g(D)\le\lfloor n/d\rfloor+4$, and Arendacz, Grzesik, Kuc and Sikora \cite{AGKS} give the bound $g(D)\le n/d+5/2$. The proofs in the present paper do not rely on these two results.

A digraph is \emph{bipartite} if its underlying graph is bipartite. Thus every arc of a bipartite digraph joins the two parts, in one direction or the other, and every cycle of a bipartite digraph has even length. Seymour and Spirkl \cite{SS} initiated the study of Conjecture~\ref{conj:CH} for bipartite digraphs. They showed that Conjecture~\ref{conj:CH} would imply the following conjecture, and they proved the latter for $k=1,2,3,4,6$ and for all $k\ge 224539$. For a recent preprint on the case $k=5$, see Bai \cite{Bai}.

\begin{conjecture}\label{conj:SS}
Let $k\ge 1$ be an integer, and let $D$ be a bipartite digraph with $b\ge 1$ vertices in each part. If every vertex of $D$ has out-degree more than $b/(k+1)$, then $g(D)\le 2k$.
\end{conjecture}

After the first version of this paper appeared on arXiv, Bo Ning drew our attention to his preprint~\cite{Ning}, dated 30 August 2026. His Theorem~1.5 implies the following bound and hence settles Conjecture~\ref{conj:CH} for all bipartite digraphs. Priority for this result belongs to Ning. We obtained our main results independently of Ning and give a different proof.

\begin{theorem}\label{thm:main}
Every bipartite digraph $D$ of order $n$ with $\delta^+(D)\ge d\ge 1$ satisfies $n\ge g(D)\,d$.
\end{theorem}

The bound of Theorem~\ref{thm:main} is attained for every even girth and every $d$. Indeed, for integers $k,d\ge 1$, replace each vertex of a cycle of length $2k$ by an independent set of $d$ vertices, and each arc by all arcs from the set that replaces its tail to the set that replaces its head. The resulting bipartite digraph has order $2kd$ and girth $2k$, and all its out-degrees are equal to $d$. When both parts have the same order, Theorem~\ref{thm:main} yields the conjecture of Seymour and Spirkl.

\begin{corollary}\label{cor:SS}
Conjecture~\ref{conj:SS} holds for every integer $k\ge 1$.
\end{corollary}

\begin{proof}
Let $D$ be a bipartite digraph with $b\ge 1$ vertices in each part in which every vertex has out-degree more than $b/(k+1)$. Theorem~\ref{thm:main} gives $2b\ge g(D)\,\delta^+(D)>g(D)\,b/(k+1)$. Hence $g(D)<2k+2$, and so $g(D)\le 2k$, because the cycles of a bipartite digraph have even length.
\end{proof}

We prove Theorem~\ref{thm:main} in a weighted form. A \emph{weighted digraph} is a pair $(D,\mu)$, where $D$ is a digraph and $\mu$ assigns a positive real number $\mu(v)$, the \emph{weight} of $v$, to every vertex $v$ of $D$. The \emph{mass} of a set $S$ of vertices is $\mass{S}=\sum_{v\in S}\mu(v)$, whereas $|S|$ always denotes the number of elements of $S$. We write $N^+(x)$ for the set of out-neighbours of a vertex $x$.

\begin{theorem}\label{thm:weighted}
Let $m\ge 1$ be an integer, and let $(D,\mu)$ be a weighted bipartite digraph with $g(D)\ge 2m$ such that $\mass{N^+(x)}\ge 1$ for every vertex $x$ of $D$. Then $\mass{V(D)}\ge 2m$.
\end{theorem}

\begin{proof}[Proof of Theorem~\ref{thm:main}, assuming Theorem~\ref{thm:weighted}]
Let $D$ be a bipartite digraph of order $n$ with $\delta^+(D)\ge d\ge 1$. Every vertex of $D$ has an out-neighbour, so $D$ contains a cycle, and $g(D)$ is finite and even. Let $m=g(D)/2$, and let $\mu(v)=1/d$ for every vertex $v$. Then $\mass{N^+(x)}\ge 1$ for every vertex $x$, and Theorem~\ref{thm:weighted} gives $n/d=\mass{V(D)}\ge 2m=g(D)$.
\end{proof}

Theorem~\ref{thm:weighted} also allows different lower bounds on the out-degrees in the two parts.

\begin{corollary}\label{cor:two}
Let $D$ be a bipartite digraph with bipartition $(A_1,A_2)$, and let $d_1,d_2\ge 1$ be integers such that every vertex of $A_1$ has out-degree at least $d_1$ and every vertex of $A_2$ has out-degree at least $d_2$. Then $|A_1|/d_2+|A_2|/d_1\ge g(D)$.
\end{corollary}

\begin{proof}
Let $m=g(D)/2$, and let $\mu(v)=1/d_2$ for $v\in A_1$ and $\mu(v)=1/d_1$ for $v\in A_2$. A vertex of $A_1$ has at least $d_1$ out-neighbours, all of them in $A_2$, so its out-mass is at least one, and similarly for a vertex of $A_2$. Theorem~\ref{thm:weighted} gives $|A_1|/d_2+|A_2|/d_1=\mass{V(D)}\ge 2m$.
\end{proof}

To see how Ning's result implies ours, let $D,A_1,A_2,d_1,d_2$ be as in Corollary~\ref{cor:two} and put $\alpha=d_2/|A_1|$ and $\beta=d_1/|A_2|$. By~\cite[Theorem~1.5]{Ning}, if $g(D)>2k$ for an integer $k\ge 1$, then $(k+1)(\alpha+\beta)\le 2$. Taking $k=g(D)/2-1$ when $g(D)\ge 4$, we obtain
\[
 g(D)\le \frac{4}{\alpha+\beta}
       \le \frac{1}{\alpha}+\frac{1}{\beta}
       =\frac{|A_1|}{d_2}+\frac{|A_2|}{d_1}.
\]
The first inequality also holds for $g(D)=2$ since $\alpha,\beta\le 1$. The second follows from $(\alpha-\beta)^2\ge 0$ and is strict when $\alpha\ne\beta$. This proves Corollary~\ref{cor:two} and, on taking $d_1=d_2=d$, Theorem~\ref{thm:main}.

Our weighted result, Theorem~\ref{thm:weighted}, follows in turn from Theorem~\ref{thm:main}. For a positive integer $L$, replace each vertex $v$ by $\lceil L\mu(v)\rceil$ independent copies and each arc by all arcs from the copies of its tail to the copies of its head. Each copy of $v$ has out-degree at least $L\mass{N^+(v)}\ge L$. Every cycle projects to a closed walk of the same length in $D$, so the girth is at least $2m$. By Theorem~\ref{thm:main}, $\sum_{v\in V(D)}\lceil L\mu(v)\rceil\ge 2mL$. Dividing by $L$ and letting $L\to\infty$ gives $\mass{V(D)}\ge 2m$.

Seymour and Spirkl \cite[1.5]{SS} also proposed a stronger, asymmetric conjecture. Let $k\ge 1$ be an integer, and let $\alpha,\beta>0$ be real numbers with $k\alpha+\beta>1$. They conjectured that $g(D)\le 2k$ for every bipartite digraph $D$ with nonempty parts $A_1$ and $A_2$ in which every vertex of $A_1$ has out-degree at least $\beta|A_2|$ and every vertex of $A_2$ has out-degree at least $\alpha|A_1|$. This would imply Conjecture~\ref{conj:CH} for all digraphs, and they proved it for $k=1$ and $k=2$. For such a digraph $D$, Corollary~\ref{cor:two}, applied with the minimum out-degrees in the two parts, gives $g(D)\le 1/\alpha+1/\beta$. Since $g(D)$ is even, this yields $g(D)\le 2k$ whenever $1/\alpha+1/\beta<2k+2$. Ning's bound yields the same conclusion whenever $\alpha+\beta>2/(k+1)$. For $k\ge 3$, taking $\alpha=1/k$ and $\beta=1/(2k)$ gives $k\alpha+\beta>1$ but $\alpha+\beta=3/(2k)\le 2/(k+1)$. Thus neither bound alone settles the asymmetric conjecture.

Ning uses the stationary distribution of a random walk to weight the sets of vertices reachable by paths of odd length. We now sketch our proof of Theorem~\ref{thm:weighted}. We consider a counterexample $(D,\mu)$ with the minimum number of vertices; a linear programming argument allows us to choose its weights so that every vertex has out-mass exactly one. The basic tool is a count of pairs: if two radii sum to less than the girth, then two vertices cannot each reach the other within the respective radius, so lower bounds on the masses of the balls at two such radii bound the total mass from below. In the extremal examples above, with weight $1/d$ on every vertex, every layer at distance less than the girth has mass one, but in general a layer can be \emph{thin}, that is, of mass less than one. If the layer at distance $j$ from a vertex is thin, then the union $F$ of the earlier layers is almost closed under taking out-neighbours, and two tools apply to it. First, we \emph{project} $F$ onto one of its parts, joining each vertex of this part to all vertices reached by a fixed first step followed by an arbitrary second step. The projection has girth at least $m$, and its mass is at least $T(m)$ by Proposition~\ref{prop:order}, an order estimate for weighted digraphs of girth at least $m$ with $T(m)=0.85m$ for $m\ge 32$; its proof, by counting the walks that return to the first few layers, occupies Section~\ref{sec:order}. Secondly, after the weights in the other part of $F$ are multiplied by a suitable constant, the minimality of $D$ applies to $F$. In Section~\ref{sec:surplus} we deduce that a deficit of the layers of one parity around a vertex forces a surplus of the layers of the other parity, and that the total surplus $P$ of the odd layers is less than an explicit constant $\cB$ when $m\ge 7$. In Section~\ref{sec:removal} we exclude from the count of pairs a set $S$ of endpoints whose even layers are unusually large, chosen so that the in-neighbours of its vertices have small mass; distances are still measured in $D$. Around every remaining vertex, each odd layer used in the count, except possibly the first one, keeps mass at least one outside $S$, and the first layer can lose mass only if the vertex has an out-neighbour in $S$. Bounding this loss, we obtain a contradiction for $m\ge 7$ from the count of pairs with both endpoints outside $S$. The girths $2m=8$, $10$ and $12$ need additional arguments.

All decimal numbers in this paper denote exact rational numbers. Several steps of the proof are inequalities between explicit rational numbers; we say that they hold \emph{by direct computation}, and we indicate the values involved. A decimal expansion followed by dots, such as $0.3272\ldots$, is the truncation of the exact value.

The paper is organised as follows. Section~\ref{sec:prelim} contains the notation and three basic tools, and Section~\ref{sec:order} the proof of Proposition~\ref{prop:order}. Section~\ref{sec:setup} sets up the minimal counterexample, settles the cases $m\le 3$, and contains the lemmas on projections and on thin layers. Section~\ref{sec:ten} treats the case $m=5$, Section~\ref{sec:surplus} the bound on $P$, and Section~\ref{sec:removal} completes the proof.

\section{Preliminaries}\label{sec:prelim}

Let $D$ be a digraph with vertex set $V(D)$. For a vertex $v$, we write $N^+(v)$ and $N^-(v)$ for the sets of out-neighbours and of in-neighbours of $v$; a vertex without out-neighbours is a \emph{sink}. For a set $X$ of vertices, $N^-(X)=\bigcup_{v\in X}N^-(v)$ is the set of vertices that have an out-neighbour in $X$, and $D[X]$ is the subdigraph induced by $X$. The \emph{length} of a walk is its number of arcs. A closed walk of positive length contains a cycle whose length is at most the length of the walk. Hence $D$ has no closed walk whose length is positive and less than $g(D)$; we call this fact the \emph{girth condition}. The distance $\dist(u,v)$ is the length of a shortest path from $u$ to $v$; thus $\dist(v,v)=0$, and we put $\dist(u,v)=\infty$ if there is no path from $u$ to $v$. For a nonempty set $X$ of vertices we write $\dist(X,v)=\min_{x\in X}\dist(x,v)$ and $\dist(v,X)=\min_{x\in X}\dist(v,x)$. For a vertex $v$ and an integer $i\ge 1$, the $i$-th \emph{layer} and the \emph{ball} of radius $i$ around $v$ are
\[
L_i(v)=\{u\in V(D):\dist(v,u)=i\}\qquad\text{and}\qquad B_i(v)=L_1(v)\cup\dots\cup L_i(v),
\]
and we put $B_0(v)=\emptyset$. Thus $B_i(v)$ is the set of the vertices other than $v$ that are reached from $v$ by a walk of length at most $i$.

Let $(D,\mu)$ be a weighted digraph. We say that a vertex $x$ \emph{sends mass} $\mass{N^+(x)\cap S}$ \emph{into} a set $S$, and the \emph{out-mass} of $x$ is $\mass{N^+(x)}$. For a real function $f$ on a set $S$ of vertices we write $\int_S f\dm=\sum_{v\in S}\mu(v)f(v)$, and $\int_S f(v)\dm(v)$ when the variable has to be displayed. For a nonempty set $F\subseteq V(D)$, we regard $D[F]$ as a weighted digraph with the restriction of $\mu$ to $F$. For a real number $y$ we write $y^+=\max\{y,0\}$.

\begin{lemma}\label{lem:walk}
Let $D$ be a digraph, and let $x$ and $y$ be vertices of $D$.
\begin{enumerate}[label=\textup{(\roman*)}]
\item If $i,j\ge 1$ are integers with $i+j<g(D)$ and $y\in B_i(x)$, then $x\notin B_j(y)$.
\item If $i\ge 0$ is an integer with $i+1<g(D)$ and $y\in B_i(x)\cup\{x\}$, then $N^+(y)\subseteq B_{i+1}(x)$.
\end{enumerate}
\end{lemma}

\begin{proof}
If $y\in B_i(x)$ and $x\in B_j(y)$, then a shortest path from $x$ to $y$ followed by a shortest path from $y$ to $x$ is a closed walk of positive length at most $i+j<g(D)$, contrary to the girth condition. For (ii), let $w\in N^+(y)$. There is a walk of length at most $i+1<g(D)$ from $x$ to $w$, so $w\ne x$ by the girth condition, and hence $w\in B_{i+1}(x)$.
\end{proof}

\begin{lemma}\label{lem:pairs}
Let $(D,\mu)$ be a weighted digraph, let $S,S'\subseteq V(D)$, and let $i,j\ge 1$ be integers with $i+j<g(D)$. Then
\[
\int_S\mass{B_i(x)\cap S'}\dm(x)+\int_{S'}\mass{B_j(y)\cap S}\dm(y)\ \le\ \mass{S}\,\mass{S'} .
\]
\end{lemma}

\begin{proof}
The left side is the sum, over all pairs $(x,y)$ with $x\in S$ and $y\in S'$, of $\mu(x)\mu(y)$ times the number of the two relations $y\in B_i(x)$ and $x\in B_j(y)$ that hold. By Lemma~\ref{lem:walk}(i), at most one of them holds, and $\sum_{x\in S}\sum_{y\in S'}\mu(x)\mu(y)=\mass{S}\,\mass{S'}$.
\end{proof}

The next lemma allows us to assume that all out-masses in a minimal counterexample are equal to one. For a weight function $\nu$ on a set $F$ and a set $S\subseteq F$ we write $\nu(S)=\sum_{v\in S}\nu(v)$.

\begin{lemma}\label{lem:normal}
Let $(D,\mu)$ be a weighted digraph in which every vertex has out-mass at least one. Then there exist a nonempty set $F\subseteq V(D)$ and a weight function $\nu$ on $F$ such that $\nu(N^+(x)\cap F)=1$ for every $x\in F$ and $\nu(F)\le\mass{V(D)}$.
\end{lemma}

\begin{proof}
We use induction on $|V(D)|$. Write $V=V(D)$, and let $\mathcal{P}$ be the set of all vectors $w\in\mathbb{R}^V$ that satisfy the constraints $w(v)\ge 0$ for $v\in V$ and $\sum_{y\in N^+(x)}w(y)\ge 1$ for $x\in V$. Then $\mathcal{P}$ is a polyhedron which contains $\mu$ and contains no line. The linear function $w\mapsto\sum_{v\in V}w(v)$ is nonnegative on $\mathcal{P}$, so its minimum over $\mathcal{P}$ is attained at a vertex $w$ of $\mathcal{P}$. Then $\sum_{v\in V}w(v)\le\mass{V}$, and among the constraints that $w$ satisfies with equality there are $|V|$ linearly independent ones. If $w(v)>0$ for every $v\in V$, then these are constraints of the second kind. There are only $|V|$ such constraints, so $w$ satisfies all of them with equality, and we may take $F=V$ and $\nu=w$. Otherwise the set $F'$ of the vertices $v$ with $w(v)>0$ is a proper subset of $V$. The constraints of the second kind show that $F'$ is nonempty and that every vertex of $F'$ sends $w$-mass at least one into $F'$. By the induction hypothesis applied to $D[F']$ with the restriction of $w$, there are a nonempty set $F\subseteq F'$ and a weight function $\nu$ on $F$ such that $\nu(N^+(x)\cap F)=1$ for every $x\in F$ and $\nu(F)\le\sum_{v\in F'}w(v)\le\mass{V}$.
\end{proof}

\section{An order estimate for the projection}\label{sec:order}

In this section the digraphs are arbitrary, not necessarily bipartite, and $m$ is a lower bound on the girth. In our application, a bipartite digraph of girth at least $2m$ is projected onto one of its parts along paths of length two, which gives a digraph of girth at least $m$.

\begin{table}[ht]
\centering
\begin{tabular}{@{}c*{10}{r}@{}}
\toprule
$m$ & $4$ & $5$ & $6$ & $7$ & $8$ & $9$ & $10$ & $11$ & $12$ & $13$\\
$T(m)$ & $2.618$ & $3.414$ & $4.34$ & $5.324$ & $6.21$ & $7.16$ & $8$ & $8.8$ & $9.6$ & $10.44$\\
\midrule
$m$ & $14$ & $15$ & $16$ & $17$ & $18$ & $19$ & $20$ & $21$ & $22$ & $23$\\
$T(m)$ & $11.3$ & $12.15$ & $13$ & $13.74$ & $14.64$ & $15.55$ & $16.5$ & $17.4$ & $18.3$ & $19.2$\\
\midrule
$m$ & $24$ & $25$ & $26$ & $27$ & $28$ & $29$ & $30$ & $31$ & & \\
$T(m)$ & $20.1$ & $21$ & $22$ & $22.95$ & $23.8$ & $24.65$ & $25.5$ & $26.35$ & & \\
\bottomrule
\end{tabular}
\caption{The numbers $T(m)$ for $4\le m\le 31$.}\label{tab:T}
\end{table}

\begin{proposition}\label{prop:order}
For an integer $m\ge 4$, let $T(m)$ be the number given in Table~\ref{tab:T} if $m\le 31$, and let $T(m)=0.85m$ if $m\ge 32$. Let $(D,\mu)$ be a weighted digraph with $g(D)\ge m$, and let $\sigma>0$ be a real number such that every vertex of $D$ has out-mass at least $\sigma$. Then $\mass{V(D)}\ge T(m)\,\sigma$.
\end{proposition}

\subsection{Growth and pairs}\label{sec:order1}

Throughout Section~\ref{sec:order} we fix an integer $m\ge 4$ for which Proposition~\ref{prop:order} fails, we write $T=T(m)$, and we derive a contradiction. Dividing all weights by $\sigma$, we obtain a weighted digraph of girth at least $m$ in which every vertex has out-mass at least one and whose mass is less than $T$. Among all weighted digraphs with these properties we choose $(D,\mu)$ so that $|V(D)|$ is minimum. By Lemma~\ref{lem:normal}, there are a nonempty set $F\subseteq V(D)$ and a weight function $\nu$ on $F$ such that $\nu(N^+(x)\cap F)=1$ for every $x\in F$ and $\nu(F)<T$. The weighted digraph $(D[F],\nu)$ has the same properties, so $F=V(D)$ by the choice of $D$. Replacing $\mu$ by $\nu$, we may therefore assume that every vertex of $D$ has out-mass exactly one. We write $V=V(D)$ and $n=\mass{V}$, so that $n<T$. Since $g(D)\ge 4$, the digraph $D$ has no opposite arcs. Throughout the section we put
\[
\lambda=1-\frac1T,\qquad k=\Bigl\lfloor\frac{m-1}{2}\Bigr\rfloor,\qquad K=\Bigl\lfloor\frac m2\Bigr\rfloor,\qquad G=\frac m2 ,
\]
so that $1\le k\le K$, $k+K=m-1$ and $0<\lambda<1$. For a vertex $v$ and an integer $i\ge 0$ we write $p_i(v)=\mass{B_i(v)}$.

\begin{lemma}\label{lem:sparse}
\begin{enumerate}[label=\textup{(\roman*)}]
\item Every nonempty proper subset $F$ of $V$ contains a vertex that sends mass at most $\mass{F}/T$ into $F$.
\item Let $v\in V$, and let $i$ be an integer with $0\le i\le m-2$. Then every vertex of $B_i(v)\cup\{v\}$ has all its out-neighbours in $B_{i+1}(v)$, and $p_{i+1}(v)\ge 1+\lambda\,p_i(v)$. In particular, $p_1(v)=1$.
\end{enumerate}
\end{lemma}

\begin{proof}
For (i), suppose that every vertex of $F$ sends mass more than $\mass{F}/T$ into $F$, and let $\sigma'$ be the least of these masses. Then $D[F]$ with the weights $\mu(x)/\sigma'$ is a weighted digraph of girth at least $m$ in which every vertex has out-mass at least one. Its mass is $\mass{F}/\sigma'<T$, and it has fewer vertices than $D$, contrary to the choice of $D$.

For (ii), the first assertion is Lemma~\ref{lem:walk}(ii), since $i+1\le m-1<g(D)$. For $i=0$ it gives $B_1(v)=N^+(v)$ and $p_1(v)=1$. Let $i\ge 1$. The set $B_i(v)$ is nonempty, and it is a proper subset of $V$ because $v\notin B_i(v)$. By (i), some vertex $u\in B_i(v)$ sends mass at most $p_i(v)/T$ into $B_i(v)$. Its other out-neighbours lie in $L_{i+1}(v)$, and hence $p_{i+1}(v)\ge p_i(v)+1-p_i(v)/T=1+\lambda\,p_i(v)$.
\end{proof}

For a vertex $v$ and a set $H\subseteq V$ we define
\[
R(v,H)=\frac12\Bigl(\mass{B_k(v)\cap H}+\mass{B_K(v)\cap H}\Bigr).
\]
This is the mass of the part of $H$ that is reached from $v$ within $s$ steps, averaged over the two radii $s=k$ and $s=K$. Note that $R(v,H\cup H')=R(v,H)+R(v,H')$ for disjoint sets $H$ and $H'$.

\begin{lemma}\label{lem:root}
\begin{enumerate}[label=\textup{(\roman*)}]
\item Every set $H\subseteq V$ satisfies $\int_H R(v,H)\dm(v)\le\mass{H}^2/2$.
\item There is a vertex $v_0$ such that $p_k(v_0)+p_K(v_0)<T$.
\end{enumerate}
\end{lemma}

\begin{proof}
Since $k+K=m-1<g(D)$, Lemma~\ref{lem:pairs} with $S=S'=H$, $i=k$ and $j=K$ gives $2\int_H R(v,H)\dm(v)\le\mass{H}^2$, which is~(i). For $H=V$ it shows that some vertex $v_0$ satisfies $R(v_0,V)\le n/2$, and then $p_k(v_0)+p_K(v_0)=2R(v_0,V)\le n<T$.
\end{proof}

The next lemma estimates the growth of the set of vertices that are reached from a vertex inside a given set. We use the weights
\[
w_j=\frac12\Bigl(\lambda^{K-j}+[\,j\le k\,]\,\lambda^{k-j}\Bigr)\quad(1\le j\le K),\qquad Z=\sum_{j=1}^{K}w_j,\qquad H_0=\frac{1}{2Z},
\]
where $[\,j\le k\,]$ equals $1$ if $j\le k$ and $0$ otherwise. Thus $2Z=\sum_{i=0}^{k-1}\lambda^i+\sum_{i=0}^{K-1}\lambda^i$. If $m$ is odd, then $k=K$ and $w_j=\lambda^{K-j}$ for all $j$. If $m$ is even, then $k=K-1$, so that $w_K=1/2$ and $w_j=(1+\lambda)\lambda^{k-j}/2$ for $1\le j\le k$.

\begin{lemma}\label{lem:growth}
Let $H$ be a nonempty proper subset of $V$, and let $v\in H$. For an integer $j\ge 0$, let $N_j$ be the set of the vertices of $H$ that are reached from $v$ by a walk in $D[H]$ whose length is at least one and at most $j$; thus $N_0=\emptyset$. Let $s\ge 1$ be an integer, and let $b_1,\dots,b_s$ be real numbers such that, for every $j$ with $1\le j\le s$, each vertex of $N_{j-1}\cup\{v\}$ sends mass at least $b_j$ into $H$. Then $\mass{N_s}\ge\sum_{j=1}^{s}\lambda^{s-j}b_j$. Moreover, if $s=K$, then $R(v,H)\ge\sum_{j=1}^{K}w_jb_j$.
\end{lemma}

\begin{proof}
We first show that $\mass{N_j}\ge\lambda\mass{N_{j-1}}+b_j$ for $1\le j\le s$. Every out-neighbour in $H$ of a vertex of $N_{j-1}\cup\{v\}$ belongs to $N_j$. If $N_{j-1}=\emptyset$, then $\mass{N_j}\ge\mass{N^+(v)\cap H}\ge b_j$. Otherwise, by Lemma~\ref{lem:sparse}(i), some vertex $u\in N_{j-1}$ sends mass at most $\mass{N_{j-1}}/T$ into $N_{j-1}$. Since $u$ sends mass at least $b_j$ into $H$, it sends mass at least $b_j-\mass{N_{j-1}}/T$ into $N_j\setminus N_{j-1}$, and the inequality follows. Since $\lambda>0$, the first assertion follows by induction on $s$. Suppose now that $s=K$. For every $j\le K$ we have $N_j\subseteq B_j(v)\cap H$, because a vertex that is reached from $v$ by a walk of positive length at most $j<g(D)$ is different from $v$. The hypothesis of the lemma holds also with $k$ in place of $s$, and therefore
\[
R(v,H)\ \ge\ \frac12\bigl(\mass{N_k}+\mass{N_K}\bigr)\ \ge\ \frac12\sum_{j=1}^{k}\lambda^{k-j}b_j+\frac12\sum_{j=1}^{K}\lambda^{K-j}b_j=\sum_{j=1}^{K}w_jb_j . \qedhere
\]
\end{proof}

The numbers $b_j$ in Lemma~\ref{lem:growth} are allowed to be negative.

\begin{lemma}\label{lem:m45}
We have $m\ge 6$.
\end{lemma}

\begin{proof}
Let $v_0$ be the vertex of Lemma~\ref{lem:root}(ii). By Lemma~\ref{lem:sparse}(ii), $p_s(v_0)\ge 1+\lambda+\dots+\lambda^{s-1}$ for $1\le s\le m-1$, and hence $p_k(v_0)+p_K(v_0)\ge 2Z$. If $m=4$, then $k=1$, $K=2$ and $2Z=2+\lambda=3-1/T=2.61802\ldots>T$. If $m=5$, then $k=K=2$ and $2Z=2+2\lambda=4-2/T=3.41417\ldots>T$. Both cases contradict Lemma~\ref{lem:root}(ii).
\end{proof}

\subsection{A second growth inequality}\label{sec:order2}

The next lemma is a weighted consequence of a theorem of Aharoni, Berger, Chudnovsky, Guo and Zerbib \cite{ABCGZ}; in this weighted form it also appears in Liu \cite[Lemma~2.2]{Liu}. We include a proof for completeness.

\begin{lemma}\label{lem:harmonic}
Let $(J,\nu)$ be a weighted digraph in which every vertex $v$ has positive out-mass $\nu^+(v)$. Then $\sum_{v\in V(J)}\nu(v)/\nu^+(v)\ge g(J)/2$.
\end{lemma}

\begin{proof}
Suppose first that $\nu(v)=1$ for every $v$, so that $J$ has no sinks and $\nu^+(v)$ is the out-degree of $v$. For a nonempty induced subdigraph $J'$ of $J$ without sinks, let $\Psi(J')=\sum_v 1/(1+d(v))$, where the sum is over the vertices $v$ of $J'$ and $d(v)$ is the out-degree of $v$ in $J'$. We choose $J'$ so that $\Psi(J')$ is minimum and, subject to this, $J'$ has as few vertices as possible. For a vertex $u$ of $J'$ let
\[
\Delta_u=-\frac{1}{1+d(u)}+\sum_{v}\frac{1}{d(v)\,(1+d(v))},
\]
where the sum is over the in-neighbours $v$ of $u$ in $J'$. This is the change of $\Psi$ when $u$ is deleted: the term of $u$ disappears, and each in-neighbour $v$ of $u$ loses one out-neighbour, which increases its term by $1/d(v)-1/(1+d(v))$. Every vertex $v$ occurs in these sums for $d(v)$ vertices $u$, and therefore $\sum_u\Delta_u=0$. If $J'-u$ has a sink, then some in-neighbour $v$ of $u$ has $d(v)=1$ and contributes $1/2\ge 1/(1+d(u))$, so that $\Delta_u\ge 0$. If $J'-u$ has no sink, then the choice of $J'$ gives $\Delta_u>0$. Consequently $\Delta_u=0$ for every $u$. Hence the deletion of any vertex $u$ creates a sink, and the equality $\Delta_u=0$ then forces $d(u)=1$ and shows that $u$ has exactly one in-neighbour. Thus $J'$ is a disjoint union of cycles, so it has at least $g(J)$ vertices, and $\sum_{v\in V(J)}1/\nu^+(v)\ge\Psi(J)\ge\Psi(J')\ge g(J)/2$.

Suppose next that all weights are rational, and let $q$ be a positive integer such that $q\,\nu(v)$ is an integer for every $v$. Replace each vertex $v$ by $q\,\nu(v)$ independent copies, and each arc by all arcs between the corresponding sets of copies. Each copy of $v$ has out-degree $q\,\nu^+(v)$, and every cycle of the new digraph projects to a closed walk of the same length in $J$, so the new digraph has girth at least $g(J)$. The case of unit weights gives $\sum_v q\,\nu(v)/(q\,\nu^+(v))\ge g(J)/2$. The general case follows by continuity.
\end{proof}

For real numbers $x<G$ and $y$ we put $f(x,y)=y+(G-y)/(G-x)$. The second inequality in part~(i) of the next lemma also appears, for $p_i<G$ and in different notation, in Liu \cite[(4.4)]{Liu}.

\begin{lemma}\label{lem:second}
Let $v\in V$, and write $p_j=p_j(v)$ and $a_j=\mass{L_j(v)}$.
\begin{enumerate}[label=\textup{(\roman*)}]
\item If $1\le i\le m-2$ and $p_{i-1}<G$, then $(G-p_{i-1})(1-a_{i+1})\le a_i$ and $p_{i+1}\ge f(p_{i-1},p_i)$.
\item Suppose that $T\le m-2$ and that $v$ is the vertex $v_0$ of Lemma~\ref{lem:root}(ii). Let $j$ be an integer with $2\le j\le k$, let $s\le p_{j-1}$ and $t\le p_j$ be real numbers, and define $y_{j-1}=s$, $y_j=t$ and $y_{i+1}=f(y_{i-1},y_i)$ for $j\le i\le K-1$. Then $y_i\le p_i$ for $j-1\le i\le K$, and consequently $\Delta_j(s,t):=y_k+y_K-T<0$.
\end{enumerate}
\end{lemma}

\begin{proof}
For (i), the first inequality is trivial if $a_{i+1}\ge 1$. Suppose that $a_{i+1}<1$, and apply Lemma~\ref{lem:harmonic} to $J=D[B_i(v)]$ with the restriction of $\mu$. By Lemma~\ref{lem:sparse}(ii), every vertex of $B_{i-1}(v)$ sends mass one into $B_i(v)$, and every vertex of $L_i(v)$ has all its out-neighbours in $B_i(v)\cup L_{i+1}(v)$, so it sends mass at least $1-a_{i+1}>0$ into $B_i(v)$. Since $g(J)\ge m$, we obtain $G\le p_{i-1}+a_i/(1-a_{i+1})$, which is the first inequality. It gives
\[
p_{i+1}=p_i+a_{i+1}\ \ge\ p_i+1-\frac{p_i-p_{i-1}}{G-p_{i-1}}=p_i+\frac{G-p_i}{G-p_{i-1}}=f(p_{i-1},p_i).
\]
For (ii), the numbers $p_i$ are nondecreasing in $i$, and $k\ge K-1$. Hence $2p_{K-1}\le p_k+p_K<T$, and therefore $p_{K-1}<T/2\le G-1$. We prove that $y_i\le p_i$ by induction on $i$; this holds for $i=j-1$ and $i=j$ by assumption. Let $j\le i\le K-1$, and suppose that $y_{i-1}\le p_{i-1}$ and $y_i\le p_i$. Then $y_{i-1}\le p_{i-1}\le p_i\le p_{K-1}<G-1$. The function $f$ is nondecreasing in $x$ when $y\le G$, and nondecreasing in $y$ when $x\le G-1$, because $\partial f/\partial x=(G-y)/(G-x)^2$ and $\partial f/\partial y=1-1/(G-x)$. Hence $y_{i+1}=f(y_{i-1},y_i)\le f(p_{i-1},y_i)\le f(p_{i-1},p_i)\le p_{i+1}$, by~(i). Finally, $\Delta_j(s,t)\le p_k+p_K-T<0$.
\end{proof}

\begin{lemma}\label{lem:m17}
We have $m\le 16$.
\end{lemma}

\begin{proof}
Suppose that $m\ge 17$, let $v_0$ be the vertex of Lemma~\ref{lem:root}(ii), and write $p_i=p_i(v_0)$ and $a_i=\mass{L_i(v_0)}$. By Lemma~\ref{lem:sparse}(ii), $p_1=1$ and $p_2\ge 1+\lambda$.

Suppose first that $17\le m\le 31$. Then $T\le m-2$ by Table~\ref{tab:T}, and Lemma~\ref{lem:second}(ii) with $j=2$, $s=1$ and $t=1+\lambda$ gives $\Delta_2(1,1+\lambda)<0$. However, the number $\Delta_2(1,1+\lambda)$ is obtained from $m$ and $T$ by finitely many rational operations, and a direct computation gives the following positive values, in order of increasing $m$ and rounded down to three decimal places: $0.028$, $0.031$, $0.059$, $0.020$, $0.064$, $0.082$, $0.131$, $0.155$, $0.209$, $0.137$, $0.145$, $0.228$, $0.338$, $0.425$, $0.538$. This is a contradiction.

Suppose now that $m\ge 32$, so that $T=0.85m$. The numbers $p_i$ are nondecreasing in $i$, and $k\ge K-1$, so Lemma~\ref{lem:root}(ii) gives $2p_{K-1}\le p_k+p_K<T$. Let $\ell\in\{k,K\}$. Then $p_{i-1}\le p_{K-1}<T/2<G$ for $1\le i\le\ell$, and Lemma~\ref{lem:second}(i) gives $1-a_{i+1}\le(p_i-p_{i-1})/(G-p_{i-1})$ for $1\le i\le\ell-1$. Since $a_1=1$ and the function $x\mapsto 1/(G-x)$ is increasing on $[0,G)$, it follows that
\[
\ell-p_\ell=\sum_{i=1}^{\ell-1}(1-a_{i+1})\ \le\ \sum_{i=1}^{\ell-1}\frac{p_i-p_{i-1}}{G-p_{i-1}}\ \le\ \int_0^{p_{\ell-1}}\frac{dx}{G-x}\ <\ \log\frac{G}{G-T/2}=\log\frac{20}{3}\ <\ 1.9 .
\]
Adding these inequalities for $\ell=k$ and $\ell=K$, we obtain $p_k+p_K>m-1-3.8\ge 0.85m=T$, because $m\ge 32$. This contradicts Lemma~\ref{lem:root}(ii).
\end{proof}

\subsection{Walks returning to earlier layers}\label{sec:order3}

By Lemmas~\ref{lem:m45} and~\ref{lem:m17}, we have $6\le m\le 16$. In this range the two growth estimates are not sufficient. If a layer has mass $1-x$ with $x>0$, then every vertex of the preceding ball sends mass at least $x$ back into that ball, and this bound improves when we take into account the vertices of the thin layer that return to a given vertex within the time permitted by the girth. We use the following notation with respect to a vertex $v_0$, which we call the \emph{root}:
\[
L_i=L_i(v_0),\qquad B_i=B_i(v_0),\qquad a_i=\mass{L_i},\qquad p_i=\mass{B_i} .
\]
For a vertex $v$ and integers $i\ge 1$ and $s\ge 0$, let $n_i(v,s)=\mass{B_s(v)\cap L_i}$ be the mass of the set of vertices of $L_i\setminus\{v\}$ that are reached from $v$ in at most $s$ steps. Finally, we put $E_0=0$ and, for $i\ge 1$,
\[
E_i=\int_{L_{i+1}}R(v,B_i)\dm(v),\qquad U_i=\int_{L_{i+1}}\sum_{j=1}^{K}w_j\,n_i(v,m-1-j)\dm(v).
\]

\begin{lemma}\label{lem:return}
Let $v_0\in V$ be an arbitrary root. Then, with the notation above,
\begin{enumerate}[label=\textup{(\roman*)}]
\item $Z\,a_i(1-a_{i+1})+U_i\le a_i^2/2+E_{i-1}$ for every integer $i$ with $1\le i\le m-2$,
\item $U_1\ge Z\,E_1$, and
\item $a_2\ge\lambda$ and $E_1\le H_0-(1-a_2)$.
\end{enumerate}
\end{lemma}

\begin{proof}
For (i), let $u\in L_i$, and for $1\le j\le K$ put $\Theta_j(u)=\{v\in L_{i+1}:\dist(v,u)\le m-1-j\}$. Let $y$ be a vertex that is equal to $u$ or is reached from $u$ by a walk in $D[B_i]$ of length at most $j-1$. By Lemma~\ref{lem:sparse}(ii), all out-neighbours of $y$ lie in $B_i\cup L_{i+1}$. None of them lies in $\Theta_j(u)$, since otherwise there would be a closed walk through $u$ whose length is positive and at most $(j-1)+1+(m-1-j)=m-1$. Hence $y$ sends mass at least $1-a_{i+1}+\mass{\Theta_j(u)}$ into $B_i$, and Lemma~\ref{lem:growth} with $H=B_i$ gives
\[
R(u,B_i)\ \ge\ Z\,(1-a_{i+1})+\sum_{j=1}^{K}w_j\mass{\Theta_j(u)} .
\]
We integrate over $u\in L_i$. For $u\in L_i$ and $v\in L_{i+1}$ we have $v\in\Theta_j(u)$ if and only if $u\in B_{m-1-j}(v)$, so that $\int_{L_i}\mass{\Theta_j(u)}\dm(u)=\int_{L_{i+1}}n_i(v,m-1-j)\dm(v)$. Hence $\int_{L_i}R(u,B_i)\dm(u)\ge Z\,a_i(1-a_{i+1})+U_i$. On the other hand, $R(u,B_i)=R(u,L_i)+R(u,B_{i-1})$, the integral of $R(u,L_i)$ over $L_i$ is at most $a_i^2/2$ by Lemma~\ref{lem:root}(i), and the integral of $R(u,B_{i-1})$ over $L_i$ is $E_{i-1}$. This proves~(i).

For (ii), let $v\in L_2$. Since $B_1=L_1$, we have $R(v,B_1)=\bigl(n_1(v,k)+n_1(v,K)\bigr)/2$, and the numbers $n_1(v,s)$ are nondecreasing in $s$. If $m$ is odd, then $m-1-j\ge K=k$ for all $j\le K$, and $\sum_jw_j\,n_1(v,m-1-j)\ge Z\,n_1(v,K)=Z\,R(v,B_1)$. If $m$ is even, then $m-1-j\ge K$ for $j\le k$, while the term with $j=K$ has weight $w_K=1/2$ and $m-1-K=k$. Hence the sum is at least $\bigl(Z-\frac12\bigr)n_1(v,K)+\frac12n_1(v,k)$, and this is at least $Z\,R(v,B_1)$ because $Z\ge 1$. Integrating over $L_2$ gives~(ii). For (iii), Lemma~\ref{lem:sparse}(ii) gives $a_1=1$ and $p_2\ge 1+\lambda$, so $a_2\ge\lambda$. Part~(i) with $i=1$ and part~(ii) give $Z(1-a_2)+Z\,E_1\le 1/2$, that is, $E_1\le H_0-(1-a_2)$.
\end{proof}

\begin{lemma}\label{lem:m6}
We have $m\ge 7$.
\end{lemma}

\begin{proof}
Suppose that $m=6$. Then $T=4.34$, $k=2$, $K=3$ and $Z=1+\lambda+\lambda^2/2$. Let the root $v_0$ be the vertex of Lemma~\ref{lem:root}(ii), and write $x=1-a_2$ and $y=1-a_3$, so that $p_2=2-x$ and $p_3=3-x-y$. By Lemma~\ref{lem:root}(ii), $p_2+p_3=5-2x-y<4.34$, that is, $x+y/2>0.33$. By Lemma~\ref{lem:return}(iii), $x\le 1-\lambda=1/T$ and $E_1\le H_0-x$. Lemma~\ref{lem:return}(i) with $i=2$, together with $U_2\ge 0$, gives $Z(1-x)y\le(1-x)^2/2+H_0-x$. Since $1-x\ge\lambda>0$, it follows that $x+y/2\le\varphi_6(x)$, where
\[
\varphi_6(x)=x+\frac{1}{2Z}\Bigl(\frac{1-x}{2}+\frac{H_0-x}{1-x}\Bigr)=x+\frac{1}{2Z}\Bigl(\frac{1-x}{2}+1-\frac{1-H_0}{1-x}\Bigr).
\]
Since $H_0<1$, the function $\varphi_6$ is concave on $(-\infty,1)$. A direct computation gives $Z=2.0657\ldots$, $H_0=0.2420\ldots$, $\varphi_6'(1/T)=1-\bigl(1/2+(1-H_0)/\lambda^2\bigr)/(2Z)=0.5692\ldots>0$ and $\varphi_6(1/T)=0.3272\ldots<0.33$. Hence $\varphi_6$ is increasing on $(-\infty,1/T]$, and $x+y/2\le\varphi_6(x)\le\varphi_6(1/T)<0.33$, a contradiction.
\end{proof}

\subsection{Girth seven}\label{sec:order4}

For $m=7$ the vertex of Lemma~\ref{lem:root}(ii) is not good enough, and we choose the root, together with a part $S$ of its out-neighbourhood, more carefully. The choice involves a slack $\gamma(v)\ge 0$, which measures by how much $\mass{B_3(v)}$ exceeds the mass of the three layers that start from the best nonempty subset of $N^+(v)$.

\begin{lemma}\label{lem:m7}
We have $m\ne 7$.
\end{lemma}

\begin{proof}
Suppose that $m=7$. Then $T=5.324$, $k=K=3$, $w_j=\lambda^{3-j}$ and $Z=1+\lambda+\lambda^2$; moreover $R(v,H)=\mass{B_3(v)\cap H}$ for every vertex $v$ and every set $H$. Throughout the proof we write $\kappa=\lambda^2$, $J=\kappa Z+\lambda(1+\lambda)+1$ and $\delta=1/8$. A direct computation gives $\lambda=0.8121\ldots$, $\kappa=0.6596\ldots$, $Z=2.4717\ldots$, $H_0=0.2022\ldots$ and $J=4.1022\ldots$\,.

For a nonempty set $S$ of vertices, let $\Lambda_2(S)$ and $\Lambda_3(S)$ be the sets of the vertices $w$ with $\dist(S,w)=1$ and with $\dist(S,w)=2$, respectively, and let $\pi(S)=1+\mass{\Lambda_2(S)}+\mass{\Lambda_3(S)}$. For a vertex $v$ let $\gamma(v)=\mass{B_3(v)}-\min_S\pi(S)$, where the minimum is over all nonempty sets $S\subseteq N^+(v)$. By the girth condition, $\Lambda_2(N^+(v))=L_2(v)$ and $\Lambda_3(N^+(v))=L_3(v)$, so that $\pi(N^+(v))=\mass{B_3(v)}$ and $\gamma(v)\ge 0$. By Lemma~\ref{lem:root}(i), $\int_V\mass{B_3(v)}\dm(v)\le n^2/2<nT/2$. Every vertex $u$ satisfies $\mass{N^-(u)}<n-1<T-1$, because $N^-(u)$ is disjoint from $N^+(u)\cup\{u\}$, and therefore
\[
\int_V\int_{N^+(v)}\gamma(u)\dm(u)\dm(v)=\int_V\gamma(u)\,\mass{N^-(u)}\dm(u)\ \le\ (T-1)\int_V\gamma\dm .
\]
Hence there is a vertex $v_1$ such that $\mass{B_3(v_1)}-\gamma(v_1)+(T-1)^{-1}\int_{N^+(v_1)}\gamma\dm<T/2$. We fix such a vertex $v_1$ and a nonempty set $S\subseteq N^+(v_1)$ for which $\pi(S)$ is minimum, and we write
\[
\Lambda_2=\Lambda_2(S),\quad\Lambda_3=\Lambda_3(S),\quad p=\mass{S},\quad a=\mass{\Lambda_2}=1-x,\quad\mass{\Lambda_3}=1-y,\quad\Gamma=\int_S\gamma\dm .
\]
Then $0<p\le 1$, $\Gamma\ge 0$ and $\pi(S)=\mass{B_3(v_1)}-\gamma(v_1)=3-x-y$. Since $\Gamma\le\int_{N^+(v_1)}\gamma\dm$ and $3-T/2=0.338$, the choice of $v_1$ gives $x+y>0.338+\Gamma/(T-1)$. Every vertex of $S$ has all its out-neighbours in $S\cup\Lambda_2$, and every vertex of $\Lambda_2$ has all its out-neighbours in $S\cup\Lambda_2\cup\Lambda_3$; moreover $v_1\notin S\cup\Lambda_2\cup\Lambda_3$, because $\dist(S,v_1)\ge 6$ by the girth condition. In particular, every vertex of $S$ sends mass at least $1-a=x$ into $S$, and so $x\le p/T$ by Lemma~\ref{lem:sparse}(i).

For $u\in S$ and $j\in\{1,2,3\}$ we put $C(u)=\mass{B_3(u)\cap S}$ and $\Theta_j(u)=\{w\in\Lambda_2:\dist(w,u)\le 6-j\}$, and we let $E=\int_S\mass{\Theta_3(u)}\dm(u)$. A vertex that is equal to $u$ or is reached from $u$ by a walk in $D[S]$ of length at most $j-1$ has no out-neighbour in $\Theta_j(u)$, by the girth condition. Hence it sends mass at least $x+\mass{\Theta_j(u)}$ into $S$.

\begin{claim}\label{cl7:E}
We have $x>\delta$, $p>T\delta$ and $x+y<0.3378+0.4\,(x-\delta)$.
\end{claim}

\begin{proof}[Proof of Claim~\ref{cl7:E}]
Since $\Theta_3(u)\subseteq\Theta_2(u)\subseteq\Theta_1(u)$, Lemma~\ref{lem:growth} with $H=S$ gives $C(u)=R(u,S)\ge Z\bigl(x+\mass{\Theta_3(u)}\bigr)$ for every $u\in S$. Integrating over $S$ and using Lemma~\ref{lem:root}(i), we obtain $Z(px+E)\le p^2/2$. Hence $E\le p^2/(2Z)-px\le H_0-x$, where the second inequality is equivalent to $(1-p)\,x\le(1-p^2)/(2Z)$, and it holds because $p\le 1$ and $x\le p/T<p/(2Z)$; here $2Z=4.9435\ldots<T$. Next, every vertex of $H=S\cup\Lambda_2$ sends mass at least $1-\mass{\Lambda_3}=y$ into $H$, so that $R(u',H)\ge Zy$ for every $u'\in\Lambda_2$, by Lemma~\ref{lem:growth}. We integrate over $\Lambda_2$. For $u'\in\Lambda_2$ and $u\in S$ we have $u\in B_3(u')$ if and only if $u'\in\Theta_3(u)$, and hence Lemma~\ref{lem:root}(i) gives $Z\,a\,y\le a^2/2+E\le a^2/2+H_0-x$. As $a=1-x>0$, it follows that $x+y\le\varphi_7(x)$, where
\[
\varphi_7(x)=x+\frac1Z\Bigl(\frac{1-x}{2}+\frac{H_0-x}{1-x}\Bigr)=x+\frac1Z\Bigl(\frac{1-x}{2}+1-\frac{1-H_0}{1-x}\Bigr).
\]
The function $\varphi_7$ is concave on $(-\infty,1)$, and a direct computation gives $\varphi_7(\delta)=0.3377\ldots<0.3378$ and $\varphi_7'(\delta)=1-\bigl(1/2+(1-H_0)/(1-\delta)^2\bigr)/Z=0.3761\ldots$\,. Hence $x+y\le\varphi_7(\delta)+\varphi_7'(\delta)(x-\delta)$. If $x\le\delta$, then this gives $x+y<0.338$, which is impossible. Thus $x>\delta$, the last inequality of the claim holds, and $p\ge Tx>T\delta$.
\end{proof}

To exploit the inequality $p>T\delta$, let $\Omega=\{w\in\Lambda_2:\dist(w,S)\le 2\}$ be the set of the vertices of $\Lambda_2$ that return to $S$ within two steps. We write $\omega=\mass{\Omega}$, and for $u\in S$ we let $A(u)=\mass{(\Lambda_2\setminus\Omega)\setminus N^+(u)}$.

\begin{claim}\label{cl7:C}
We have $p^2/2\ge\int_S C\dm\ge pZx+Jx\omega+\kappa\int_S A\dm$, and every vertex $u\in S$ satisfies $\gamma(u)\ge C(u)-x-\omega-A(u)$.
\end{claim}

\begin{proof}[Proof of Claim~\ref{cl7:C}]
The first inequality is Lemma~\ref{lem:root}(i). Let $u\in S$. The out-neighbours of $u$ in $\Lambda_2$ lie in $\Omega\setminus\Theta_1(u)$ or in $(\Lambda_2\setminus\Omega)\cap N^+(u)$, and the latter set has mass $a-\omega-A(u)$. Hence $u$ sends mass at least $x+\mass{\Theta_1(u)\cap\Omega}+A(u)$ into $S$, and Lemma~\ref{lem:growth} with this number as $b_1$ and with $b_j=x+\mass{\Theta_j(u)\cap\Omega}$ for $j=2,3$ gives
\[
C(u)\ \ge\ Zx+\kappa A(u)+\kappa\mass{\Theta_1(u)\cap\Omega}+\lambda\mass{\Theta_2(u)\cap\Omega}+\mass{\Theta_3(u)\cap\Omega}.
\]
We integrate over $u\in S$, using $\int_S\mass{\Theta_j(u)\cap\Omega}\dm(u)=\int_\Omega\mass{B_{6-j}(w)\cap S}\dm(w)$. Let $w\in\Omega$, and choose $s_0\in S$ with $\dist(w,s_0)\le 2$. Every vertex of $S$ sends mass at least $x$ into $S$. Hence, by Lemma~\ref{lem:growth}, for $i\in\{1,2,3\}$ the vertices of $S$ that are reached from $s_0$ by a walk in $D[S]$ of length at least one and at most $i$ have mass at least $x(1+\lambda+\dots+\lambda^{i-1})$, and they are reached from $w$ by a walk of length at most $2+i$. Therefore $\mass{B_3(w)\cap S}\ge x$, $\mass{B_4(w)\cap S}\ge(1+\lambda)x$ and $\mass{B_5(w)\cap S}\ge Zx$, and the second inequality follows, because $\kappa Z+\lambda(1+\lambda)+1=J$.

For the last assertion, let $S'=N^+(u)\cap(\Lambda_2\setminus\Omega)$, so that $\mass{S'}=a-\omega-A(u)$. If $S'=\emptyset$, then the right side of the inequality is $C(u)-1\le p-1\le 0\le\gamma(u)$. Otherwise $\gamma(u)\ge\mass{B_3(u)}-\pi(S')$ by the definition of $\gamma$. The sets $S'$, $\Lambda_2(S')$ and $\Lambda_3(S')$ are disjoint subsets of $B_3(u)$, and they are disjoint from $S$, because every vertex of $S'$ has distance greater than two to $S$. Hence $\mass{B_3(u)}\ge C(u)+\mass{S'}+\pi(S')-1$, and so $\gamma(u)\ge C(u)+\mass{S'}-1=C(u)-x-\omega-A(u)$.
\end{proof}

We now complete the proof of the lemma. Write $\mathcal{C}=\int_S C\dm$ and $\mathcal{A}=\int_S A\dm$. Integrating the last inequality of Claim~\ref{cl7:C} over $S$, we obtain $\Gamma\ge\mathcal{C}-px-p\omega-\mathcal{A}$, and the first part of that claim gives $\kappa\mathcal{A}\le\mathcal{C}-pZx-Jx\omega$ and $\mathcal{C}\le p^2/2$. Since $Z-\kappa=1+\lambda=T(1-\kappa)$, it follows that
\[
\kappa\Gamma\ \ge\ (Z-\kappa)px-(1-\kappa)\,\mathcal{C}+(Jx-\kappa p)\,\omega\ \ge\ (1-\kappa)\,p\Bigl(Tx-\frac p2\Bigr)+(Jx-\kappa p)\,\omega .
\]
Recall that $x>\delta\ge p\delta$. Since $\mathcal{A}\ge 0$, Claim~\ref{cl7:C} gives $p^2/2\ge pZx+Jx\omega\ge p^2Z\delta+Jp\delta\,\omega$, that is, $\omega\le p\,\sigma_0$ with $\sigma_0=(1/2-Z\delta)/(J\delta)$; here $Z\delta=0.3089\ldots<1/2$. As $J\delta=0.5127\ldots<\kappa$, we obtain $(Jx-\kappa p)\,\omega=J(x-p\delta)\,\omega+(J\delta-\kappa)\,p\,\omega\ge-(\kappa-J\delta)\,p^2\sigma_0$, and therefore
\[
\kappa\Gamma\ \ge\ (1-\kappa)\,Tp\,(x-p\delta)+p^2\Bigl((1-\kappa)\Bigl(T\delta-\frac12\Bigr)-(\kappa-J\delta)\,\sigma_0\Bigr).
\]
Using $(1-\kappa)T=Z-\kappa$ again, we find that the expression in the outer brackets equals
\[
\kappa\Bigl(\frac12-\delta\Bigr)-\frac{\kappa\,(1/2-Z\delta)}{J\delta}=\frac{\kappa}{J\delta}\Bigl(\delta\Bigl(Z+J\Bigl(\frac12-\delta\Bigr)\Bigr)-\frac12\Bigr),
\]
which is positive, because a direct computation gives $\delta\bigl(Z+J(1/2-\delta)\bigr)=0.5012\ldots>1/2$. Since $p>T\delta$ and $x-p\delta\ge x-\delta>0$, we conclude that $\kappa\Gamma\ge(1-\kappa)\,T^2\delta\,(x-\delta)$. By Claim~\ref{cl7:E},
\[
x+y\ <\ 0.3378+0.4\,(x-\delta)\ \le\ 0.3378+\frac{0.4\,\kappa}{(1-\kappa)\,T^2\delta}\,\Gamma\ <\ 0.338+\frac{\Gamma}{T-1},
\]
where the last step uses $\Gamma\ge 0$ and the values $0.4\kappa/\bigl((1-\kappa)T^2\delta\bigr)=0.2187\ldots$ and $1/(T-1)=0.2312\ldots$\,. This contradicts the lower bound for $x+y$ obtained above.
\end{proof}

\subsection{Girths eight and nine}\label{sec:order5}

By Lemmas~\ref{lem:m6} and~\ref{lem:m7}, we have $8\le m\le 16$. For the rest of Section~\ref{sec:order} we let the root $v_0$ be the vertex of Lemma~\ref{lem:root}(ii), we use the notation of Section~\ref{sec:order3} with respect to this root, and we write
\[
a=a_2=1-x,\qquad b=a_3=1-y,\qquad c=a_4=1-z .
\]
Thus $p_2=2-x$, $p_3=3-x-y$ and $p_4=4-x-y-z$.

\begin{lemma}\label{lem:transfer}
For every vertex $v\in L_3$ and every integer $s\ge 1$ we have $n_2(v,s+1)\ge\lambda\,n_1(v,s)$.
\end{lemma}

\begin{proof}
Let $X=B_s(v)\cap L_1$, so that $\mass{X}=n_1(v,s)$. The assertion is trivial if $X=\emptyset$, so suppose that $X\ne\emptyset$. By Lemma~\ref{lem:sparse}, some vertex $u\in X$ sends mass at most $\mass{X}/T$ into $X$ and at most $1-\mass{X}$ into $L_1\setminus X$, and its remaining out-neighbours lie in $L_2$. Hence $u$ sends mass at least $1-\mass{X}/T-(1-\mass{X})=\lambda\mass{X}$ into $L_2$, and all its out-neighbours in $L_2$ belong to $B_{s+1}(v)$.
\end{proof}

\begin{lemma}\label{lem:m89}
We have $m\ge 10$.
\end{lemma}

\begin{proof}
Suppose that $m\in\{8,9\}$. Then $K=4$, and $k=3$ if $m=8$, while $k=4$ if $m=9$. We put
\[
\rho=\frac{m-7}{2},\qquad\theta=\frac{m-1-T}{2},\qquad\psi(t)=t-\frac1Z\Bigl(\frac{t^2}{2}+t-1+H_0\Bigr),
\]
so that $\rho=1/2$ and $\theta=0.395$ if $m=8$, and $\rho=1$ and $\theta=0.42$ if $m=9$. A direct computation gives $\lambda=0.8389\ldots$, $Z=2.8381\ldots$ and $H_0=0.1761\ldots$ for $m=8$, and $\lambda=0.8603\ldots$, $Z=3.2373\ldots$ and $H_0=0.1544\ldots$ for $m=9$. By Lemma~\ref{lem:root}(ii), we have $p_k+p_K=m-1-2(x+y+\rho z)<T$, that is, $x+y+\rho z>\theta$.

We first show that $U_2\ge\rho E_2$. Let $v\in L_3$, and write $n_i(s)=n_i(v,s)$. The numbers $m-1-j$ for $j=1,2,3,4$ are $6,5,4,3$ if $m=8$, and $7,6,5,4$ if $m=9$. In both cases the term with time four has weight at least $\rho$, because $w_3=(1+\lambda)/2$ for $m=8$ and $w_4=1$ for $m=9$, and the terms with $j\le 2$ have time at least five. By Lemma~\ref{lem:transfer}, $n_2(5)\ge\lambda n_1(4)$. Hence the sum $\sum_{j=1}^{4}w_j\,n_2(m-1-j)$ is at least
\[
\rho\,n_2(4)+(w_1+w_2)\,n_2(5)\ \ge\ \rho\,n_2(4)+\lambda(w_1+w_2)\,n_1(4)\ \ge\ \rho\bigl(n_1(4)+n_2(4)\bigr),
\]
because $\lambda(w_1+w_2)$ equals $1.1901\ldots$ for $m=8$ and $\lambda^3(1+\lambda)=1.1846\ldots$ for $m=9$. Since $R(v,B_2)\le n_1(4)+n_2(4)$, integrating over $L_3$ gives $U_2\ge\rho E_2$.

Next we show that $\lambda\le a<1.4$ and $b>0$. We have $a\ge\lambda$ by Lemma~\ref{lem:return}(iii). By Lemma~\ref{lem:sparse}(ii), $p_3\ge 1+\lambda p_2$ and $p_4\ge 1+\lambda p_3$, that is, $y\le(1+a)/T$ and $z\le(2+a-y)/T$. Since $1-\rho/T>0$, it follows that $x+y+\rho z\le\chi(a)$, where $\chi(t)=1-t+(1-\rho/T)(1+t)/T+\rho(2+t)/T$. The function $\chi$ is affine and decreasing, and a direct computation gives $\chi(1.4)=0.2291\ldots$ for $m=8$ and $\chi(1.4)=0.3632\ldots$ for $m=9$, so that $\chi(1.4)<\theta$. Hence $a<1.4$, and $b=1-y\ge 1-(1+a)/T>0$.

By Lemma~\ref{lem:return} and the inequality $U_2\ge\rho E_2$, we have $Z\,a\,y+\rho E_2\le a^2/2+E_1\le a^2/2+H_0+a-1$ and $Z\,b\,z\le b^2/2+E_2$. We add $\rho$ times the second inequality to the first, substitute $y=1-b$, and divide by $Zb$. Since $1/(2Z)=H_0$, this gives $\rho z\le a-\psi(a)/b+\rho H_0b$, and as $x+y=2-a-b$, we obtain
\[
x+y+\rho z\ \le\ 2-(1-\rho H_0)\,b-\frac{\psi(a)}{b}\ \le\ 2-2\sqrt{(1-\rho H_0)\,\psi(a)}\ \le\ 2-2\sqrt{(1-\rho H_0)\,\psi(\lambda)} .
\]
Here we used the inequality between the arithmetic and the geometric mean, and the fact that $\psi$ is increasing on $[\lambda,1.4]$; indeed, $\psi'(t)=1-(t+1)/Z>0$ for $t<Z-1$, and $Z-1>1.4$. By direct computation, $\psi(\lambda)$ equals $0.7096\ldots$ for $m=8$ and $0.7414\ldots$ for $m=9$, and $(1-\rho H_0)\,\psi(\lambda)$ equals $0.6471\ldots$ and $0.6269\ldots$, while $(1-\theta/2)^2$ equals $0.6440\ldots$ and $0.6241$, respectively. Hence $x+y+\rho z<2-2(1-\theta/2)=\theta$, a contradiction.
\end{proof}

\subsection{Girths ten to sixteen}\label{sec:order6}

By Lemma~\ref{lem:m89}, we have $10\le m\le 16$, so that $K\ge 5$ and $k\ge 4$. We keep the root $v_0$ and the notation of Section~\ref{sec:order5}, and we use the constants
\[
a_*=\begin{cases}1.25&\text{if }m=10,\\ 1.2&\text{if }m\ge 11,\end{cases}\qquad
\rho=\begin{cases}1/2&\text{if }m=10,\\ 1&\text{if }m\ge 11,\end{cases}\qquad\vartheta=1.15 .
\]
The numerical data for this range are collected in Tables~\ref{tab:ret} and~\ref{tab:coefU}.

\begin{table}[ht]
\centering
\begin{tabular}{@{}rrccccc@{}}
\toprule
$m$ & $T$ & $\Delta_2(1,1+a_*)$ & $\Delta_3(1+\lambda,2.2+\lambda)$ & $p_*$ & corner value & final difference\\
\midrule
$10$ & $8$ & $0.011$ & $0.062$ & $4.54$ & $0.028$ & $0.080$\\
$11$ & $8.8$ & $0.016$ & $0.155$ & $4.53$ & $0.016$ & $0.260$\\
$12$ & $9.6$ & $0.064$ & $0.175$ & $4.57$ & $0.011$ & $0.115$\\
$13$ & $10.44$ & $0.126$ & $0.222$ & $4.60$ & $0.012$ & $0.051$\\
$14$ & $11.3$ & $0.134$ & $0.223$ & $4.62$ & $0.030$ & $0.043$\\
$15$ & $12.15$ & $0.200$ & $0.284$ & $4.65$ & $0.004$ & $0.104$\\
$16$ & $13$ & $0.233$ & $0.312$ & $4.67$ & $0.001$ & $0.110$\\
\bottomrule
\end{tabular}
\caption{Numerical data for $10\le m\le 16$. All entries except those in the columns $m$, $T$ and $p_*$ are rounded down to three decimal places.}\label{tab:ret}
\end{table}

\begin{lemma}\label{lem:abc}
We have $\lambda\le a<a_*$, $0.7<b<1.2$ and $c>0$.
\end{lemma}

\begin{proof}
We have $T\le m-2$ by Table~\ref{tab:T}, and $a\ge\lambda$ by Lemma~\ref{lem:return}(iii). Recall that $p_1=1$, $p_2=1+a\ge 1+\lambda$ and $p_3=p_2+b$. If $a\ge a_*$, then Lemma~\ref{lem:second}(ii) with $j=2$, $s=1$ and $t=1+a_*$ gives $\Delta_2(1,1+a_*)<0$. If $b\ge 1.2$, then Lemma~\ref{lem:second}(ii) with $j=3$, $s=1+\lambda$ and $t=2.2+\lambda$ gives $\Delta_3(1+\lambda,2.2+\lambda)<0$. However, a direct computation shows that these two numbers have the positive values given in Table~\ref{tab:ret}. Hence $a<a_*$ and $b<1.2$. By Lemma~\ref{lem:sparse}(ii), $b=p_3-p_2\ge 1-p_2/T>1-(1+a_*)/T\ge 1-2.25/8>0.7$ and $c=p_4-p_3\ge 1-p_3/T>1-(2.2+a_*)/T>0$.
\end{proof}

\begin{lemma}\label{lem:U2}
We have $U_2\ge\vartheta E_2$ and $U_3\ge\rho E_3$.
\end{lemma}

\begin{proof}
For the first inequality, let $v\in L_3$, and write $n_i(s)=n_i(v,s)$, $\eta_1=n_1(K)$ and $\eta_2=n_2(K)$. Since $R(v,B_2)\le\eta_1+\eta_2$, it suffices to show that $\sum_{j=1}^{K}w_j\,n_2(m-1-j)\ge\vartheta\,(\eta_1+\eta_2)$. We keep only the terms with $j\le k$, whose total weight is $Z'=Z-(K-k)/2$. For these terms $m-1-j\ge K$, with equality only for $j=k$, and $n_2(K+1)\ge\max\{\eta_2,\lambda\eta_1\}$ by Lemma~\ref{lem:transfer}. Hence the sum is at least $w_k\,\eta_2+(Z'-w_k)\max\{\eta_2,\lambda\eta_1\}$. Let $c_0=Z'\lambda/(1+\lambda)$. We have $Z'\ge\frac12(1+\lambda)\sum_{i=0}^{k-1}\lambda^i$, with equality if $m$ is even. Since $k\ge 4$ and $\lambda\ge 7/8$, it follows that $c_0\ge\frac12\lambda\sum_{i=0}^{3}\lambda^i\ge\frac{7}{16}\sum_{i=0}^{3}(7/8)^i=11865/8192>\vartheta$; moreover $w_k\le 1<c_0$. If $\eta_2\ge\lambda\eta_1$, then the last expression equals $Z'\eta_2=c_0(\eta_2+\eta_2/\lambda)\ge c_0(\eta_1+\eta_2)$. If $\eta_2<\lambda\eta_1$, then it exceeds $c_0(\eta_1+\eta_2)$ by $(c_0-w_k)(\lambda\eta_1-\eta_2)>0$, since $(Z'-w_k)\lambda-c_0=\lambda(c_0-w_k)$. This proves the first inequality.

For the second inequality, let $v\in L_4$, and write $n_3(s)=n_3(v,s)$ and $\xi_s=\mass{B_s(v)\cap B_2}$ for integers $s\ge 0$. Then $R(v,B_3)=\frac12\bigl(n_3(k)+n_3(K)\bigr)+\frac12\bigl(\xi_k+\xi_K\bigr)$, and it suffices to show that $\sum_{j=1}^{K}w_j\,n_3(m-1-j)\ge\rho\,R(v,B_3)$. Let $t\ge 1$ be an integer with $\xi_{t-1}>0$. By Lemma~\ref{lem:sparse}(i), some vertex of the set $X=B_{t-1}(v)\cap B_2$ sends mass at most $\xi_{t-1}/T$ into $X$. The other out-neighbours of this vertex in $B_2$ belong to $B_t(v)$ and have mass at most $\xi_t-\xi_{t-1}$, and its remaining out-neighbours lie in $B_t(v)\cap L_3$, by Lemma~\ref{lem:sparse}(ii) and because $v\in L_4$. Hence $n_3(t)\ge 1-\xi_{t-1}/T-(\xi_t-\xi_{t-1})=1+\lambda\,\xi_{t-1}-\xi_t$. Now let $s\ge 0$ and $\ell\ge 1$ be integers, let $1<T_0\le T$ and $\lambda_0=1-1/T_0$, and let $u_1,\dots,u_\ell$ be nonnegative real numbers with $u_i\ge\lambda_0u_{i+1}$ for $1\le i<\ell$. Put $\bar u=\sum_{i=1}^{\ell}u_i$ and $\hat u=u_1+(\bar u-u_1)/T_0$, and let $b_*$ be a real number with $\mass{B_2}\le b_*$ and $\hat u\,b_*\le\bar u$. We claim that
\[
\sum_{i=1}^{\ell}u_i\,n_3(s+i)\ \ge\ \bar u\Bigl(\frac{1}{b_*}-\frac{1}{T_0}\Bigr)\xi_s .
\]
This is trivial if $\xi_s=0$. Otherwise $\xi_{s+i-1}\ge\xi_s>0$ for every $i\ge 1$, and the previous inequality and $\lambda\ge\lambda_0$ give
\[
\sum_{i=1}^{\ell}u_i\,n_3(s+i)\ \ge\ \bar u+\lambda_0u_1\xi_s-\sum_{i=1}^{\ell-1}(u_i-\lambda_0u_{i+1})\,\xi_{s+i}-u_\ell\,\xi_{s+\ell}\ \ge\ \bar u+\lambda_0u_1\xi_s-\hat u\,b_* ,
\]
because the coefficients $u_i-\lambda_0u_{i+1}$ and $u_\ell$ are nonnegative, their sum is $\bar u-\lambda_0(\bar u-u_1)=\hat u$, and $\xi_{s+i}\le\mass{B_2}\le b_*$. The difference between the right side and $\bar u(1/b_*-1/T_0)\,\xi_s$ is an affine function of $\xi_s$ whose value at $0$ is $\bar u-\hat u\,b_*\ge 0$ and whose value at $b_*$ is $b_*\bigl(\lambda_0u_1-\hat u+\bar u/T_0\bigr)=0$. Hence it is nonnegative on $[0,b_*]$, which proves the claim.

\begin{table}[ht]
\centering
\begin{tabular}{@{}lcccccc@{}}
\toprule
$m$ & $T_0$ & $b_*$ & $(u_1,\dots,u_\ell)$ & $\bar u$ & $\hat u\,b_*$ & $\bar u\,(1/b_*-1/T_0)$\\
\midrule
$10$ & $8$ & $2.25$ & $(0.35,0.35,0.35)$ & $1.05$ & $0.984375$ & $0.3354\ldots$\\
$11,13,15$ & $8.8$ & $2.2$ & $(\lambda_0,\lambda_0^2,\lambda_0^3,\lambda_0^4)$ & $2.9855\ldots$ & $2.4748\ldots$ & $1.0178\ldots$\\
$12,14,16$ & $9.6$ & $2.2$ & $(0.44,0.40,0.36,0.32)$ & $1.52$ & $1.2155$ & $0.5325\ldots$\\
\bottomrule
\end{tabular}
\caption{The coefficients used in the proof of Lemma~\ref{lem:U2}.}\label{tab:coefU}
\end{table}

We apply the claim with the data of Table~\ref{tab:coefU}. In each row $T_0\le T$, the inequalities $u_i\ge\lambda_0u_{i+1}$ and $\hat u\,b_*\le\bar u$ hold, and $\mass{B_2}=1+a<1+a_*=b_*$ by Lemma~\ref{lem:abc}. Suppose first that $m$ is odd. Then $k=K\ge 5$, $\rho=1$, and the left side of the required inequality is $\sum_{i=0}^{K-1}\lambda^i\,n_3(K+i)$. Since $\lambda\ge\lambda_0$, the claim with $s=K$ shows that the terms with $1\le i\le 4$ contribute at least $\bar u(1/b_*-1/T_0)\,\xi_K\ge\xi_K$, and the term with $i=0$ is $n_3(K)$. Since $k=K$, we have $n_3(K)+\xi_K=R(v,B_3)$, and the required inequality follows. Suppose now that $m$ is even. Then $k=K-1$, and the left side is $\frac12\,n_3(k)+\sum_{i=0}^{k-1}\frac12(1+\lambda)\lambda^i\,n_3(K+i)$. We apply the claim with $s=k$ and with $s=K$ and add the two inequalities. The right side of the sum is at least $\rho\,(\xi_k+\xi_K)/2$, because $\bar u(1/b_*-1/T_0)$ exceeds $1/4$ for $m=10$ and $1/2$ for $m\ge 12$. On the left side, the coefficients of $n_3(K),n_3(K+1),\dots$ are $(0.35,0.70,0.70,0.35)$ for $m=10$ and $(0.44,0.84,0.76,0.68,0.32)$ for $m\ge 12$. We add $\frac12\bigl(n_3(k)+n_3(K)\bigr)$ to both sides. The resulting left side is at most the left side of the required inequality. Indeed, for $m=10$ we have $\lambda=7/8$, and the numbers $(1+\lambda)\lambda^i/2$ for $i=0,1,2,3$ are $0.9375$, $0.8203\ldots$, $0.7177\ldots$ and $0.6280\ldots$, which are at least $0.5+0.35$, $0.70$, $0.70$ and $0.35$. For $m\ge 12$ we have $\lambda\ge\lambda_0=0.8958\ldots$ and $k-1\ge 4$, and the numbers $(1+\lambda)\lambda^i/2$ for $i=0,\dots,4$ are at least $0.9479\ldots$, $0.8491\ldots$, $0.7607\ldots$, $0.6814\ldots$ and $0.6104\ldots$, hence at least $0.5+0.44$, $0.84$, $0.76$, $0.68$ and $0.32$. Thus the left side of the required inequality is at least $\frac12\bigl(n_3(k)+n_3(K)\bigr)+\rho\,(\xi_k+\xi_K)/2\ge\rho\,R(v,B_3)$.
\end{proof}

\begin{lemma}\label{lem:m1016}
The case $10\le m\le 16$ is impossible.
\end{lemma}

\begin{proof}
By Lemma~\ref{lem:return}(i) with $i=2,3,4$, Lemma~\ref{lem:return}(iii), Lemma~\ref{lem:U2} and $U_4\ge 0$, we have
\[
Z\,a\,y+\vartheta E_2\le\frac{a^2}{2}+H_0+a-1,\qquad Z\,b\,z+\rho E_3\le\frac{b^2}{2}+E_2,\qquad Z\,c\,(1-a_5)\le\frac{c^2}{2}+E_3 .
\]
We multiply these three inequalities by $1/\vartheta$, $1$ and $\rho$, respectively, add them, substitute $y=1-b$ and $z=1-c$, and divide by $Zc$. Since $1/(2Z)=H_0$, $c>0$ and $p_4=1+a+b+c$, this gives $p_4+\rho a_5\ge 1+\rho+a+(1-\rho H_0)\,c+\Psi(a,b)/c$, where
\[
\Psi(a,b)=b-H_0b^2+\frac{1}{\vartheta}\Bigl(a(1-b)-H_0a^2-\frac{a-1+H_0}{Z}\Bigr).
\]
Let $p_*$ be the number given in Table~\ref{tab:ret}, and consider the polynomial $\Xi(a,b)=4(1-\rho H_0)\,\Psi(a,b)-(p_*-2-a)^2$. For a fixed $b$ it is concave in $a$, and for a fixed $a$ it is concave in $b$, because $1-\rho H_0>0$. Hence the minimum of $\Xi$ over the rectangle $[\lambda,a_*]\times[0.7,1.2]$ is attained at one of its four corners. A direct computation shows that the least of the four corner values is at least the positive number given in the sixth column of Table~\ref{tab:ret}. By Lemma~\ref{lem:abc}, the point $(a,b)$ lies in this rectangle, and therefore $4(1-\rho H_0)\,\Psi(a,b)>(p_*-2-a)^2$. By the inequality between the arithmetic and the geometric mean, $(1-\rho H_0)\,c+\Psi(a,b)/c\ge 2\sqrt{(1-\rho H_0)\,\Psi(a,b)}>p_*-2-a$, and hence $p_4+\rho a_5>p_*-1+\rho$.

If $m=10$, then $k=4$, $K=5$ and $\rho=1/2$, so that $p_k+p_K=2p_4+a_5>2p_*-1=T+0.08$, contrary to Lemma~\ref{lem:root}(ii). Suppose that $m\ge 11$. Then $\rho=1$, and we have shown that $p_5>p_*$. Let $t_0=f\bigl(1+\lambda,f(1,1+\lambda)\bigr)$. By Lemma~\ref{lem:second}(ii) with $j=2$, $s=1$ and $t=1+\lambda$, we have $p_4\ge t_0$. Now Lemma~\ref{lem:second}(ii) with $j=5$, $s=t_0$ and $t=p_*$ gives $\Delta_5(t_0,p_*)<0$; note that $5\le k$. However, a direct computation shows that $\Delta_5(t_0,p_*)$ is at least the positive number given in the last column of Table~\ref{tab:ret}. This contradiction completes the proof.
\end{proof}

\begin{proof}[Proof of Proposition~\ref{prop:order}]
The integer $m\ge 4$ fixed at the beginning of Section~\ref{sec:order1} satisfies $6\le m\le 16$ by Lemmas~\ref{lem:m45} and~\ref{lem:m17}, and then $m\ge 10$ by Lemmas~\ref{lem:m6}, \ref{lem:m7} and~\ref{lem:m89}. This contradicts Lemma~\ref{lem:m1016}.
\end{proof}

\section{The minimal counterexample}\label{sec:setup}

We now turn to the proof of Theorem~\ref{thm:weighted}. Suppose that it fails for some integer $m\ge 1$, which we fix for the rest of the paper. Among all weighted bipartite digraphs of girth at least $2m$ in which every vertex has out-mass at least one and whose mass is less than $2m$, we choose $(D,\mu)$ so that $|V(D)|$ is minimum. An induced subdigraph of a bipartite digraph is bipartite, and its girth is not smaller. Hence, exactly as in Section~\ref{sec:order1}, Lemma~\ref{lem:normal} and the choice of $D$ allow us to assume that every vertex of $D$ has out-mass exactly one. We write $V=V(D)$ and $n=\mass{V}$, so that $n<2m$. We fix a bipartition $(A_1,A_2)$ of $D$ and write $a=\mass{A_1}$ and $b=\mass{A_2}$, where the parts are named so that $a\ge b$. By a \emph{part} we mean one of the sets $A_1$ and $A_2$. For a part $U$, we write $U'$ for the other part and $a_U=\mass{U}$. Every vertex of $U$ has all its out-neighbours and all its in-neighbours in $U'$; in particular, both parts are nonempty. For sets $X,Y\subseteq V$, we write $e(X,Y)$ for the sum of $\mu(x)\mu(y)$ over all arcs $xy$ of $D$ with $x\in X$ and $y\in Y$. Thus $e(X,Y)=\int_X\mass{N^+(x)\cap Y}\dm(x)=\int_Y\mass{N^-(y)\cap X}\dm(y)$.

\begin{lemma}\label{lem:min}
Let $F$ be a nonempty proper subset of $V$, and let $\nu$ be a weight function on $F$ such that $\nu(N^+(x)\cap F)\ge 1$ for every $x\in F$. Then $\nu(F)\ge 2m$.
\end{lemma}

\begin{proof}
The weighted digraph $(D[F],\nu)$ is bipartite, it has girth at least $2m$, every vertex of it has out-mass at least one, and it has fewer vertices than $D$. By the choice of $D$, its mass is at least $2m$.
\end{proof}

\begin{lemma}\label{lem:small}
We have $m\ge 4$.
\end{lemma}

\begin{proof}
If $m=1$, then a vertex of $A_1$ sends mass one into $A_2$, so $b\ge 1$, and similarly $a\ge 1$. Hence $n\ge 2$, a contradiction. If $m=2$, then $D$ has no opposite arcs, so that $e(V,V)\le ab\le n^2/4$. On the other hand, $e(V,V)=\int_V\mass{N^+(x)}\dm(x)=n$. Thus $n\ge 4$, a contradiction.

Suppose finally that $m=3$, so that $g(D)\ge 6$. Here we use an argument of Seymour and Spirkl \cite[5.1 and 5.2]{SS}, in a weighted form. Let $U$ be a part, let $x\in U$, and write $L_i=L_i(x)$. Then $\mass{L_1}=1$. Since every arc of $D$ joins the two parts, Lemma~\ref{lem:walk}(ii) shows that every vertex of $L_1$ has all its out-neighbours in $L_2$, and every vertex of $L_2$ has all its out-neighbours in $L_1\cup L_3$. Hence $e(L_1,L_2)=1$ and $e(L_2,L_1)+e(L_2,L_3)=\mass{L_2}$. Since $D$ has no opposite arcs, $e(L_1,L_2)+e(L_2,L_1)\le\mass{L_1}\mass{L_2}=\mass{L_2}$, and it follows that $e(L_2,L_3)\ge 1$. For a vertex $y\in U'$ let $\iota(y)=\mass{N^-(y)}$. Then $e(L_2,L_3)\le\int_{L_3}\iota\dm$, and therefore $1\le\int_{L_3(x)}\iota(y)\dm(y)$ for every $x\in U$. We integrate this inequality over $x\in U$. Let $y\in U'$. If $y\in L_3(x)$, then $x\notin N^-(y)$, and $x\notin N^+(y)$ by the girth condition. The sets $N^-(y)$ and $N^+(y)$ are disjoint subsets of $U$ of masses $\iota(y)$ and $1$. Hence the set of all $x\in U$ with $y\in L_3(x)$ has mass at most $a_U-1-\iota(y)$, and we obtain
\[
a_U\ \le\ \int_{U'}\iota(y)\bigl(a_U-1-\iota(y)\bigr)\dm(y)\ \le\ a_U(a_U-1)-\frac{a_U^2}{a_{U'}} .
\]
Here we used $\int_{U'}\iota\dm=e(U,U')=a_U$ and the Cauchy--Schwarz inequality $\int_{U'}\iota^2\dm\ge a_U^2/a_{U'}$. Thus $a_U\ge 2+a_U/a_{U'}$. Adding these inequalities for the two parts, we obtain $n\ge 4+a/b+b/a\ge 6$, a contradiction.
\end{proof}

By Lemma~\ref{lem:small}, we have $m\ge 4$, and from now on we write $M=T(m)$, where $T(m)$ is the number defined in Proposition~\ref{prop:order}. The following lemma is the only place where Proposition~\ref{prop:order} is used.

\begin{lemma}\label{lem:proj}
Let $F\subseteq V$, let $U$ be a part with $F\cap U\ne\emptyset$, and let $\sigma>0$. Suppose that every vertex $x\in F\cap U$ has an out-neighbour $\phi(x)\in F$ that sends mass at least $\sigma$ into $F$. Then $\mass{F\cap U}\ge M\sigma$. In particular, $a\ge b\ge M$.
\end{lemma}

\begin{proof}
Let $\Pi$ be the digraph with vertex set $F\cap U$ in which there is an arc from $x$ to $x'$ if and only if $x'\in N^+(\phi(x))\cap F$; we call it a \emph{projection} of $D[F]$ onto $F\cap U$. It has no loops, since $D$ has no opposite arcs. If $x_1x_2\dots x_\ell x_1$ is a cycle of $\Pi$, then $x_1\phi(x_1)x_2\phi(x_2)\dots x_\ell\phi(x_\ell)x_1$ is a closed walk of length $2\ell$ in $D$, so $2\ell\ge 2m$. Hence $g(\Pi)\ge m$. With the restriction of $\mu$ to $F\cap U$, every vertex $x$ of $\Pi$ has out-mass $\mass{N^+(\phi(x))\cap F}\ge\sigma$, and Proposition~\ref{prop:order} gives $\mass{F\cap U}\ge M\sigma$. The last assertion follows with $F=V$ and $\sigma=1$.
\end{proof}

Let $U$ be a part and let $x\in U$. For an integer $i\ge 0$ we write
\[
C_i(x)=\sum_{\ell=1}^{i}\mass{L_{2\ell-1}(x)}\qquad\text{and}\qquad Y_i(x)=\sum_{\ell=1}^{i}\mass{L_{2\ell}(x)}
\]
for the mass of the first $i$ layers at odd distance from $x$ and the mass of the first $i$ layers at even distance, so that $C_0(x)=Y_0(x)=0$. We call these numbers the \emph{odd counts} and the \emph{even counts} of $x$. A layer is \emph{thin} if its mass is less than one.

\begin{lemma}\label{lem:blayers}
Let $U$ be a part and let $x\in U$.
\begin{enumerate}[label=\textup{(\roman*)}]
\item For every $i\ge 1$, we have $L_i(x)\subseteq U'$ if $i$ is odd, and $L_i(x)\subseteq U\setminus\{x\}$ if $i$ is even. Consequently, $C_i(x)=\mass{B_{2i-1}(x)\cap U'}\le a_{U'}$ and $Y_i(x)=\mass{B_{2i}(x)\cap U}<a_U$ for every $i\ge 1$.
\item If $1\le j\le 2m-2$ and $y\in L_j(x)$, then $N^+(y)\subseteq B_{j+1}(x)$.
\item $\mass{L_1(x)}=1$ and $\mass{L_2(x)}\ge 1$.
\end{enumerate}
\end{lemma}

\begin{proof}
Part~(i) holds because the arcs of $D$ join the two parts, and part~(ii) is Lemma~\ref{lem:walk}(ii), since $j+1\le 2m-1<g(D)$. For (iii), $L_1(x)=N^+(x)$ has mass one, and by (i) and (ii) every vertex of $L_1(x)$ has all its out-neighbours in $L_2(x)$.
\end{proof}

The following lemma is the main tool for the analysis of thin layers. The idea of projecting onto one part and using a thin layer to obtain a set that is almost closed under taking out-neighbours goes back to Seymour and Spirkl \cite[Section~4]{SS}.

\begin{lemma}\label{lem:thin}
Let $U$ be a part, let $x\in U$, and let $\theta<1$.
\begin{enumerate}[label=\textup{(\roman*)}]
\item If $2\le i\le m$ and $\mass{L_{2i-1}(x)}=\theta$, then $Y_{i-1}(x)\ge M$ and $Y_{i-1}(x)+C_{i-1}(x)/(1-\theta)\ge 2m$.
\item If $2\le i\le m-1$ and $\mass{L_{2i}(x)}=\theta$, then $C_i(x)\ge M$ and $C_i(x)+Y_{i-1}(x)/(1-\theta)\ge 2m$.
\end{enumerate}
\end{lemma}

\begin{proof}
Write $L_j=L_j(x)$ and $B_j=B_j(x)$. For (i), let $F=B_{2i-2}$. This is a nonempty proper subset of $V$, because it contains $L_1$ and does not contain $x$. By Lemma~\ref{lem:blayers}, the set $F\cap U$ is nonempty and has mass $Y_{i-1}(x)$, the set $F\cap U'$ has mass $C_{i-1}(x)$, every vertex of $L_j$ with $j\le 2i-3$ has all its out-neighbours in $F$, and every vertex of $L_{2i-2}$ has all its out-neighbours in $F\cup L_{2i-1}$. Thus every vertex of $F\cap U'$ sends mass one into $F$, and every vertex of $F\cap U$ sends mass at least $1-\theta>0$ into $F$. In particular, every vertex of $F\cap U$ has an out-neighbour in $F$, and this out-neighbour sends its full mass one into $F$. By Lemma~\ref{lem:proj} with $\sigma=1$, we obtain $Y_{i-1}(x)=\mass{F\cap U}\ge M$. Next, let $\nu(y)=\mu(y)/(1-\theta)$ for $y\in F\cap U'$ and $\nu(y)=\mu(y)$ for $y\in F\cap U$. With respect to $\nu$, every vertex of $F$ sends mass at least one into $F$, and Lemma~\ref{lem:min} gives $\nu(F)=Y_{i-1}(x)+C_{i-1}(x)/(1-\theta)\ge 2m$.

The proof of (ii) is the same with the roles of the two parts exchanged. Let $F=B_{2i-1}$. Then $F\cap U'$ has mass $C_i(x)$ and $F\cap U$ has mass $Y_{i-1}(x)$, every vertex of $F\cap U$ sends mass one into $F$, and every vertex of $F\cap U'$ sends mass at least $1-\theta$ into $F$. Lemma~\ref{lem:proj}, applied to $F$ and the part $U'$, gives $C_i(x)\ge M$, and Lemma~\ref{lem:min}, applied to the weights obtained from $\mu$ by multiplying the weights in $F\cap U$ by $1/(1-\theta)$, gives $C_i(x)+Y_{i-1}(x)/(1-\theta)\ge 2m$.
\end{proof}

\section{Girth ten}\label{sec:ten}

In this section we exclude the case $m=5$, which is not covered by the general argument of Sections~\ref{sec:surplus} and~\ref{sec:removal}. We adapt the arguments of Seymour and Spirkl \cite[Sections~5 and~8]{SS}.

\begin{lemma}\label{lem:ten}
We have $m\ne 5$.
\end{lemma}

\begin{proof}
Suppose that $m=5$. Then $M=3.414$, $g(D)\ge 10$ and $a+b<10$. Since $a\ge b\ge M$ by Lemma~\ref{lem:proj}, we have $b<5$ and $a<10-M$.

\begin{claim}\label{cl10:in}
Every vertex $y\in A_2$ satisfies $\mass{N^-(y)}\le a-M$.
\end{claim}

\begin{proof}[Proof of Claim~\ref{cl10:in}]
Suppose that $\mass{N^-(y)}>a-M$, and write $L_i=L_i(y)$, $C_i=C_i(y)$ and $Y_i=Y_i(y)$. No vertex of $L_1\cup L_3\cup L_5\cup L_7$ is an in-neighbour of $y$, by the girth condition, and hence $C_4\le a-\mass{N^-(y)}<M$. By Lemma~\ref{lem:thin}(ii), none of $L_4$, $L_6$ and $L_8$ is thin, so that $Y_3\le Y_4-1<b-1<4$ and $Y_2\le Y_4-2<3<M$. By Lemma~\ref{lem:thin}(i), neither $L_3$ nor $L_5$ is thin. Thus $C_3\ge 3$, and $\theta=\mass{L_7}=C_4-C_3$ satisfies $\theta<M-3<1$. Lemma~\ref{lem:thin}(i) with $i=4$ gives
\[
10\ \le\ Y_3+\frac{C_3}{1-\theta}\ <\ 4+\frac{M-\theta}{1-\theta}\ <\ 4+\frac{3}{4-M}=9.1194\ldots ,
\]
because the function $\theta\mapsto(M-\theta)/(1-\theta)$ is increasing on $[0,1)$. This is a contradiction.
\end{proof}

Let $H$ be the digraph with vertex set $V$ whose arcs are all arcs of $D$ from $A_2$ to $A_1$, together with all pairs $xy$ such that $x\in A_1$ and $y\in L_1(x)\cup L_3(x)$. Thus $H$ is bipartite with bipartition $(A_1,A_2)$. We write $N^+_H$ and $N^-_H$ for neighbourhoods in $H$, and $e_H(X,Y)$ for the mass of the arcs of $H$ from $X$ to $Y$. We have $N^+_H(y)=N^+(y)$ for $y\in A_2$ and $N^-_H(x)=N^-(x)$ for $x\in A_1$, and $N^+_H(x)=L_1(x)\cup L_3(x)$ has mass $C_2(x)$ for $x\in A_1$. For $\ell\ge 1$, a closed walk of length $2\ell$ in $H$ yields a closed walk in $D$ whose length is positive and at most $4\ell$. Hence $H$ has no closed walk of length two or four; in particular, $H$ has no opposite arcs. For $x\in A_1$ we write $p(x)=\mass{N^-(x)}$.

\begin{claim}\label{cl10:square}
We have $b^2\ge\int_{A_1}\bigl(p^2+2p\,C_2\bigr)\dm$.
\end{claim}

\begin{proof}[Proof of Claim~\ref{cl10:square}]
Let $y\in A_2$, and put
\[
S_y=N^+_H(y),\qquad T_y=\bigcup_{x\in S_y}N^+_H(x),\qquad R_y=\Bigl(\,\bigcup_{w\in T_y}N^+_H(w)\Bigr)\setminus S_y .
\]
Thus $S_y,R_y\subseteq A_1$, $T_y\subseteq A_2$ and $\mass{S_y}=1$. We have $e_H(S_y,T_y)=\int_{S_y}C_2\dm$, and $e_H(S_y,T_y)+e_H(T_y,S_y)\le\mass{S_y}\mass{T_y}=\mass{T_y}$, since $H$ has no opposite arcs. Every vertex of $T_y$ sends, in $H$, mass one into $S_y\cup R_y$, so that $e_H(T_y,S_y)+e_H(T_y,R_y)=\mass{T_y}$. Hence $\int_{R_y}p\dm\ge e_H(T_y,R_y)\ge\int_{S_y}C_2\dm$. We integrate this inequality over $y\in A_2$. A vertex $x\in A_1$ belongs to $S_y$ if and only if $y\in N^-(x)$, so the integral of the right side is $\int_{A_1}p\,C_2\dm$. If $x\in R_y$, then $y\notin N^-_H(x)$, because $x\notin S_y$, and $y\notin N^+_H(x)$, because $H$ has no closed walk of length four. The sets $N^-_H(x)$ and $N^+_H(x)$ are disjoint subsets of $A_2$ of masses $p(x)$ and $C_2(x)$. Hence the set of all $y\in A_2$ with $x\in R_y$ has mass at most $b-p(x)-C_2(x)$, and we obtain $\int_{A_1}p\,C_2\dm\le\int_{A_1}p\,(b-p-C_2)\dm$. Since $\int_{A_1}p\dm=e(A_2,A_1)=b$, this is the claim.
\end{proof}

\begin{claim}\label{cl10:a}
We have $a>5.16$.
\end{claim}

\begin{proof}[Proof of Claim~\ref{cl10:a}]
By the Cauchy--Schwarz inequality, $\int_{A_1}p^2\dm\ge b^2/a$, and so Claim~\ref{cl10:square} gives $2\int_{A_1}p\,C_2\dm\le b^2(1-1/a)$. Let $x_0$ be a vertex of $A_1$ for which $C_2(x_0)$ is minimum. Then $\int_{A_1}p\,C_2\dm\ge b\,C_2(x_0)$, and hence $C_2(x_0)\le b\,(1-1/a)/2$. This number is less than $2$. Indeed, if $a<5$, then $b\,(1-1/a)\le a-1<4$, and if $a\ge 5$, then $b\,(1-1/a)<(10-a)(1-1/a)\le 4$, because the function $t\mapsto(10-t)(1-1/t)$ is decreasing for $t\ge\sqrt{10}$ and equals $4$ at $t=5$. Write $L_i=L_i(x_0)$. The layer $L_3$ has mass $C_2(x_0)-1<1$, and Lemma~\ref{lem:thin}(i) with $i=2$ gives $\mass{L_2}\ge M$. Every vertex of $L_2$ has all its out-neighbours in $L_1\cup L_3$, which is a subset of $A_2$ of mass $C_2(x_0)$. By Claim~\ref{cl10:in} and $b<10-a$, we obtain $M\le\mass{L_2}=e(L_2,L_1\cup L_3)\le(a-M)\,C_2(x_0)<\psi(a)$, where
\[
\psi(t)=\frac12\,(10-t)\Bigl(1-\frac1t\Bigr)(t-M) .
\]
On the interval $[M,5.16]$ both $1-1/t$ and $(10-t)(t-M)$ are nonnegative and increasing, the latter because $(10+M)/2>5.16$. Hence $\psi$ is increasing on this interval, and a direct computation gives $\psi(5.16)=3.4064\ldots<M$. Since $a\ge M$ and $\psi(a)>M$, it follows that $a>5.16$.
\end{proof}

By Claim~\ref{cl10:a} and the inequality $a<10-M$, the numbers $\kappa=(10-a)/a$, $\delta=1/(11-a)$ and $\eta=2\kappa\delta+\delta^2$ satisfy $0.51<M/(10-M)<\kappa<1$ and $0<\delta<1/(1+M)<0.227$.

\begin{claim}\label{cl10:point}
Every vertex $x\in A_1$ satisfies
\[
p(x)^2+2p(x)\,C_2(x)\ \ge\ 2(\kappa+2)\,p(x)-\kappa^2-\frac{\eta\,\bigl(Y_2(x)-2\bigr)}{M-1} .
\]
\end{claim}

\begin{proof}[Proof of Claim~\ref{cl10:point}]
Fix $x\in A_1$, and write $p=p(x)$, $L_i=L_i(x)$, $C_2=C_2(x)$ and $Y_i=Y_i(x)$. Suppose first that $Y_2<2$. Then $L_4$ is thin, and Lemma~\ref{lem:thin}(ii) gives $C_2\ge M>\kappa+2$. Hence the left side is at least $2(\kappa+2)p$. Since $Y_2\ge 1$, the right side is at most $2(\kappa+2)p-\kappa^2+\eta/(M-1)$, and this is less than $2(\kappa+2)p$, because $(M-1)\kappa^2-\eta>(M-1)\kappa^2-0.454\,\kappa-0.0516>0$; here the last expression is increasing in $\kappa$ for $\kappa\ge 0.51$ and positive at $\kappa=0.51$. Suppose next that $Y_2\ge 2$ and $C_2\ge 2$. Then $p^2+2p\,C_2\ge p^2+4p=2(\kappa+2)p-\kappa^2+(p-\kappa)^2$, and the inequality follows. Suppose finally that $C_2<2$. Then $L_3$ is thin, of mass $C_2-1$, and Lemma~\ref{lem:thin}(i) with $i=2$ gives $Y_1\ge M$ and $Y_1+1/(2-C_2)\ge 10$. The layer $L_4$ is not thin, since otherwise $C_2\ge M$ by Lemma~\ref{lem:thin}(ii). Hence $Y_2\ge Y_1+1\ge M+1$ and $Y_1\le Y_2-1<a-1$. It follows that $1/(2-C_2)\ge 10-Y_1>11-a$, that is, $C_2>2-\delta$. Therefore
\[
p^2+2p\,C_2\ \ge\ p^2+2(2-\delta)\,p=2(\kappa+2)p-\kappa^2+(p-\kappa-\delta)^2-\eta\ \ge\ 2(\kappa+2)p-\kappa^2-\eta,
\]
and the inequality follows because $Y_2-2\ge M-1$.
\end{proof}

We now complete the proof of the lemma. By Lemma~\ref{lem:pairs} with $S=S'=A_1$ and $i=j=4$, we have $\int_{A_1}Y_2\dm\le a^2/2$. We integrate the inequality of Claim~\ref{cl10:point} over $A_1$ and use Claim~\ref{cl10:square} and $\int_{A_1}p\dm=b$. This gives
\[
b^2-2(\kappa+2)\,b\ \ge\ -\kappa^2a-\frac{\eta}{M-1}\Bigl(\frac{a^2}{2}-2a\Bigr).
\]
The function $s\mapsto s^2-2(\kappa+2)s$ is increasing for $s\ge\kappa+2$, and $\kappa+2<3<M\le b<10-a$. Hence the left side is less than $(10-a)^2-2(\kappa+2)(10-a)$. Since $\kappa a=10-a$, we have $(10-a)^2-2(\kappa+2)(10-a)+\kappa^2a=(10-a)\bigl((10-a)(1-1/a)-4\bigr)$. Dividing by $10-a=\kappa a$, we conclude that
\[
\xi(a)<\omega(a)\,(a-4),\qquad\text{where }\xi(t)=4-(10-t)\Bigl(1-\frac1t\Bigr)\ \text{ and }\ \omega(a)=\frac{2\delta+\delta^2/\kappa}{2(M-1)} .
\]
As $a$ increases, $\delta$ increases and $\kappa$ decreases, so $\omega(a)$ is increasing in $a$. A direct computation gives $\omega(5.3)=0.0798\ldots<0.081$ and $\omega(10-M)=0.1143\ldots<0.116$, and also $\xi(5.16)=0.0979\ldots>0.081\cdot 1.16$ and $\xi(5.3)=0.1867\ldots>0.116\cdot 1.3$. Moreover, $\xi'(t)=1-10/t^2>0.6$ for $t\ge 5.16$. If $5.16<a\le 5.3$, then $\xi(a)\ge\xi(5.16)+0.6\,(a-5.16)>0.081\,(a-4)\ge\omega(a)\,(a-4)$. If $5.3<a<10-M$, then $\xi(a)\ge\xi(5.3)+0.6\,(a-5.3)>0.116\,(a-4)\ge\omega(a)\,(a-4)$. In both cases we have a contradiction.
\end{proof}

\section{Surpluses and deficits of the layer counts}\label{sec:surplus}

By Lemmas~\ref{lem:small} and~\ref{lem:ten}, we have $m=4$ or $m\ge 6$. Throughout Sections~\ref{sec:surplus} and~\ref{sec:removal} we use the following notation:
\begin{gather*}
c=m-M,\qquad r=\Bigl\lfloor\frac m2\Bigr\rfloor,\qquad h=\Bigl\lceil\frac m2\Bigr\rceil,\qquad B=M-h,\qquad B'=M-r,\qquad\cB=\frac{BB'}{M-1},\\
z=\frac{a-b}{2},\qquad s_{A_1}=z,\qquad s_{A_2}=-z,\qquad X_U=m+1-s_U\quad\text{for a part }U .
\end{gather*}
Thus $r+h=m$ and $h-r\in\{0,1\}$, and $s_{U'}=-s_U$ for each part $U$.

\begin{lemma}\label{lem:param}
\begin{enumerate}[label=\textup{(\roman*)}]
\item $M\ge 0.65m$ and $c>1$; consequently $M>h\ge r\ge 2$, and $B$, $B'$ and $\cB$ are positive.
\item $0\le z<c$, and $a_U<m+s_U$ and $X_U>M+1$ for each part $U$.
\end{enumerate}
\end{lemma}

\begin{proof}
For $m\le 31$, the inequalities $M\ge 0.65m$ and $c>1$ are checked in Table~\ref{tab:T}; the least value of $M/m$ is $0.6545$ and the least value of $c$ is $1.382$, both attained for $m=4$. For $m\ge 32$ we have $M=0.85m$ and $c=0.15m$. Hence $M\ge 0.65m>(m+1)/2\ge h$. For (ii), recall that $a\ge b\ge M$ and $a+b<2m$. Thus $0\le z=(a+b)/2-b<m-M$, $a=(a+b)/2+z<m+z$ and $b=(a+b)/2-z<m-z$, and $X_U\ge m+1-z>m+1-c=M+1$.
\end{proof}

For a vertex $x$, we define the \emph{surplus} and the \emph{deficit of the odd counts} at $x$ by
\[
P(x)=\frac12\Bigl(\bigl(C_r(x)-r\bigr)^++\bigl(C_h(x)-h\bigr)^+\Bigr)\quad\text{and}\quad Q(x)=\frac12\Bigl(\bigl(r-C_r(x)\bigr)^++\bigl(h-C_h(x)\bigr)^+\Bigr),
\]
and the \emph{surplus} and the \emph{deficit of the even counts} at $x$ by
\begin{gather*}
P'(x)=\frac12\Bigl(\bigl(Y_{h-1}(x)-(h-1)\bigr)^++\bigl(Y_r(x)-r\bigr)^+\Bigr),\\
Q'(x)=\frac12\Bigl(\bigl((h-1)-Y_{h-1}(x)\bigr)^++\bigl(r-Y_r(x)\bigr)^+\Bigr).
\end{gather*}
The radii of the two odd counts are $2r-1$ and $2h-1$, and those of the two even counts are $2h-2$ and $2r$; in both cases they sum to $2m-2$. For a part $U$ we put $P_U=\int_UP\dm$, and we define $Q_U$, $P'_U$ and $Q'_U$ similarly. We write $P=P_{A_1}+P_{A_2}$, and similarly $Q$, $P'$ and $Q'$, for the sums over the two parts. Finally, $P'_{U,\mathrm{out}}$ is the integral of $P'$ over the set of the vertices $x\in U$ with $Q(x)=0$, and $P'_{\mathrm{out}}=P'_{A_1,\mathrm{out}}+P'_{A_2,\mathrm{out}}$.

\begin{lemma}\label{lem:PQ}
We have $P-Q\le ab-m(a+b)/2<-z^2$, and $P'_U-Q'_U\le a_U(a_U-m+1)/2$ for each part $U$.
\end{lemma}

\begin{proof}
For every vertex $x$ we have $P(x)-Q(x)=\bigl(C_r(x)+C_h(x)\bigr)/2-m/2$. Since $(2r-1)+(2h-1)<2m\le g(D)$, Lemma~\ref{lem:pairs} with $S=A_1$ and $S'=A_2$ and Lemma~\ref{lem:blayers}(i) give $\int_{A_1}C_r\dm+\int_{A_2}C_h\dm\le ab$ and $\int_{A_1}C_h\dm+\int_{A_2}C_r\dm\le ab$. Adding these two inequalities, we obtain $P-Q\le ab-m(a+b)/2$. Since $ab=(a+b)^2/4-z^2$ and $a+b<2m$, the right side is less than $-z^2$. For the second assertion, note that $P'(x)-Q'(x)=\bigl(Y_{h-1}(x)+Y_r(x)\bigr)/2-(m-1)/2$ for $x\in U$. Since $(2h-2)+2r<2m$, Lemma~\ref{lem:pairs} with $S=S'=U$ gives $\int_UY_{h-1}\dm+\int_UY_r\dm\le a_U^2$.
\end{proof}

A deficit of the odd counts is caused by thin layers at odd distance, and Lemma~\ref{lem:thin} bounds the mass of a thin layer from below. The resulting bound on the deficit is expressed by the following numbers. Let $s\in\{z,-z\}$ and $X=m+1-s$, so that $X>M+1$ by Lemma~\ref{lem:param}. For integers $q\ge 1$ and $t\ge 2$ we define a number $f_s(q,t)$ as follows. If $t\le q$ and $q-t+1<c+s$, then we let
\[
d_{t-1}=0,\qquad d_i=d_{i-1}+\frac{i-1-d_{i-1}}{X+q-i}\quad\text{for } i=t,t+1,\dots,q,
\]
and we put $f_s(q,t)=d_q$. In all other cases we put $f_s(q,t)=0$.

\begin{lemma}\label{lem:f}
Let $s\in\{z,-z\}$ and $X=m+1-s$, and let $q\ge 1$ and $t\ge 2$ be integers such that $t\le q$ and $j=q-t+1<c+s$. Then
\[
X\,f_s(q,t)=\Phi_X(q,t),\qquad\text{where }\Phi_X(q,t)=\sum_{i=t}^{q}(i-1)\,\frac{X}{X+q-i}\cdot\frac{X-1}{X+q-i-1},
\]
and $0\le X\,f_s(q,t)\le jq-j(j+1)/2\le q(q-1)/2$. If, in addition, $q\le h$, then $X\,f_s(q,t)\le j(m-j)/2$. Moreover, $\Phi_X(q,t)$ is a nondecreasing function of $X$ on $(1,\infty)$.
\end{lemma}

\begin{proof}
For $t\le i\le q$ we have $d_i=\bigl(1-1/(X+q-i)\bigr)d_{i-1}+(i-1)/(X+q-i)$. The product of the multipliers $(X+q-l-1)/(X+q-l)$ over $l=i+1,\dots,q$ telescopes to $(X-1)/(X+q-i-1)$, and therefore $d_q$ is the sum of the numbers $(i-1)(X-1)/\bigl((X+q-i)(X+q-i-1)\bigr)$ over $i=t,\dots,q$. Multiplying by $X$, we obtain the formula for $X\,f_s(q,t)$. The two fractions in each term of $\Phi_X(q,t)$ lie in $(0,1]$ and are nondecreasing in $X$. Hence $\Phi_X(q,t)$ is nondecreasing in $X$, and $0\le\Phi_X(q,t)\le\sum_{i=t}^{q}(i-1)=jq-j(j+1)/2$. The function $j\mapsto jq-j(j+1)/2$ is nondecreasing on the integers $j\le q-1$, and its value at $j=q-1$ is $q(q-1)/2$; note that $j\le q-1$ because $t\ge 2$. Finally, $jq-j(j+1)/2=j(2q-1-j)/2$, and $2q-1\le m$ if $q\le h$.
\end{proof}

\begin{lemma}\label{lem:odd}
Let $U$ be a part, let $x\in U$, and write $s=s_U$.
\begin{enumerate}[label=\textup{(\roman*)}]
\item Suppose that $C_q(x)<q$ for some $q\in\{r,h\}$, and let $t$ be the least integer with $t\ge 2$ such that the layer $L_{2t-1}(x)$ is thin. Then $2\le t\le q$ and $Y_{t-1}(x)\ge M$, none of the layers $L_2(x),L_4(x),\dots,L_{2q}(x)$ is thin, $Y_p(x)-p\ge M+1-t$ for $p\in\{h-1,r\}$, and $q-C_q(x)\le f_s(q,t)$.
\item Suppose that $Y_p(x)<p$ for some $p\in\{h-1,r\}$, and let $t$ be the least integer with $t\ge 2$ such that the layer $L_{2t}(x)$ is thin. Then $2\le t\le p$ and $C_t(x)\ge M$, none of the layers $L_1(x),L_3(x),\dots,L_{2p+1}(x)$ is thin, $C_q(x)-q\ge M-t$ for $q\in\{r,h\}$, and $p-Y_p(x)\le f_{-s}(p,t)$.
\end{enumerate}
\end{lemma}

\begin{proof}
Write $L_i=L_i(x)$, $C_i=C_i(x)$, $Y_i=Y_i(x)$ and $X=X_U=m+1-s$. For (i), since $\mass{L_1}=1$ and $C_q<q$, one of the layers $L_3,L_5,\dots,L_{2q-1}$ is thin. Hence $2\le t\le q$, and $Y_{t-1}\ge M$ by Lemma~\ref{lem:thin}(i). The layer $L_2$ is not thin, and if $L_{2i}$ were thin for some $i$ with $2\le i\le q$, then Lemma~\ref{lem:thin}(ii) would give $C_q\ge C_i\ge M>h\ge q$. For $p\in\{h-1,r\}$ we have $t-1\le p\le q$, and hence $Y_p\ge Y_{t-1}+(p-t+1)\ge M+p-t+1$. Similarly, $Y_q\ge M+q-t+1$. Since $Y_q<a_U<m+s$ by Lemmas~\ref{lem:blayers}(i) and~\ref{lem:param}, the number $j=q-t+1$ satisfies $1\le j<c+s$, so that $f_s(q,t)=d_q$. Let $t\le i\le q$. Then $Y_{i-1}\le Y_q-(q-i+1)<m+s-(q-i+1)$, that is, $2m-Y_{i-1}>X+q-i$. We claim that $C_i\ge 1+\bigl(1-1/(X+q-i)\bigr)C_{i-1}$. This is clear if $L_{2i-1}$ is not thin. If $L_{2i-1}$ is thin, of mass $\theta$, then Lemma~\ref{lem:thin}(i) gives $C_{i-1}/(1-\theta)\ge 2m-Y_{i-1}>X+q-i$. Hence $\theta>1-C_{i-1}/(X+q-i)$, and the claim follows from $C_i=C_{i-1}+\theta$. In terms of the numbers $\zeta_i=i-C_i$, the claim reads $\zeta_i\le\bigl(1-1/(X+q-i)\bigr)\zeta_{i-1}+(i-1)/(X+q-i)$. By the choice of $t$, none of the layers $L_1,L_3,\dots,L_{2t-3}$ is thin, so that $\zeta_{t-1}\le 0=d_{t-1}$. A comparison with the recursion that defines the numbers $d_i$ gives $\zeta_i\le d_i$ for $t-1\le i\le q$, by induction on $i$. Therefore $q-C_q=\zeta_q\le d_q=f_s(q,t)$.

The proof of (ii) is analogous, with the roles of the layers at odd and at even distance exchanged; the layers at odd distance from $x$ lie in the other part $U'$, and this is why the index $s$ changes its sign. One of the layers $L_4,\dots,L_{2p}$ is thin, so $2\le t\le p$, and $C_t\ge M$ by Lemma~\ref{lem:thin}(ii). If $L_{2i-1}$ were thin for some $i$ with $2\le i\le p+1$, then Lemma~\ref{lem:thin}(i) would give $Y_p\ge Y_{i-1}\ge M>p$. For $q\in\{r,h\}$ we have $t\le q\le p+1$, and hence $C_q\ge M+q-t$ and $C_{p+1}\ge M+p+1-t$. Since $C_{p+1}\le a_{U'}<m-s$, the number $j=p-t+1$ satisfies $1\le j<c-s$. For $t\le i\le p$ we have $C_i\le C_{p+1}-(p+1-i)<m-s-(p+1-i)$, that is, $2m-C_i>X'+p-i$ with $X'=X_{U'}=m+1+s$. As before, Lemma~\ref{lem:thin}(ii) now gives $Y_i\ge 1+\bigl(1-1/(X'+p-i)\bigr)Y_{i-1}$ for $t\le i\le p$, and since $t-1-Y_{t-1}\le 0$, the same comparison shows that $p-Y_p\le f_{-s}(p,t)$.
\end{proof}

We now combine Lemmas~\ref{lem:PQ} and~\ref{lem:odd}: a deficit of the odd counts at a vertex is bounded by a multiple of the surplus of the even counts at the same vertex, and conversely.

\begin{lemma}\label{lem:couple}
Let $\alpha_{A_1},\alpha_{A_2},\beta_{A_1},\beta_{A_2}$ be nonnegative real numbers such that, for each part $U$ and $s=s_U$,
\begin{enumerate}[label=\textup{(C\arabic*)}]
\item $f_s(r,t)+f_s(h,t)\le 2\alpha_U\,(M+1-t)$ for every integer $t$ with $2\le t\le h$, and
\item $f_s(h-1,t)+f_s(r,t)\le 2\beta_U\,(M-t)$ for every integer $t$ with $2\le t\le r$.
\end{enumerate}
Let $\eps=\max\{\alpha_{A_1}\beta_{A_2},\alpha_{A_2}\beta_{A_1}\}$. Then
\[
(1-\eps)\,P+\min\{\alpha_{A_1},\alpha_{A_2}\}\,P'_{\mathrm{out}}\ <\ \sum_{U\in\{A_1,A_2\}}\alpha_U\,\frac{(m+s_U)(1+s_U)}{2}-z^2 .
\]
\end{lemma}

\begin{proof}
Let $U$ be a part, write $s=s_U$, and let $x\in U$ with $Q(x)>0$. Let $t$ be the least integer with $t\ge 2$ such that $L_{2t-1}(x)$ is thin. By Lemma~\ref{lem:odd}(i), $2\le t\le h$, we have $P'(x)\ge M+1-t>0$, and $\bigl(q-C_q(x)\bigr)^+\le f_s(q,t)$ for each $q\in\{r,h\}$; if $C_q(x)\ge q$, then the last inequality holds because $f_s(q,t)\ge 0$. Hence~(C1) gives $Q(x)\le\frac12\bigl(f_s(r,t)+f_s(h,t)\bigr)\le\alpha_U\,(M+1-t)\le\alpha_U\,P'(x)$. Integrating over the vertices $x\in U$ with $Q(x)>0$, we obtain $Q_U\le\alpha_U\bigl(P'_U-P'_{U,\mathrm{out}}\bigr)$. In the same way, Lemma~\ref{lem:odd}(ii) and condition~(C2) for the part $U'$ show that $Q'(x)\le\beta_{U'}\,P(x)$ for every $x\in U$ with $Q'(x)>0$; here we use $s_{U'}=-s$. Hence $Q'_U\le\beta_{U'}P_U$. By Lemma~\ref{lem:PQ}, $P'_U\le Q'_U+a_U(a_U-m+1)/2$. The function $y\mapsto y(y-m+1)/2$ is increasing for $y\ge(m-1)/2$, and $(m-1)/2<M\le a_U<m+s$. Hence $P'_U<\beta_{U'}\,P_U+(m+s)(1+s)/2$, and therefore
\[
Q_U\ \le\ \alpha_U\beta_{U'}\,P_U+\alpha_U\,\frac{(m+s_U)(1+s_U)}{2}-\alpha_U\,P'_{U,\mathrm{out}} .
\]
We add these inequalities for the two parts and use $\alpha_U\beta_{U'}\le\eps$. Since $P<Q-z^2$ by Lemma~\ref{lem:PQ}, the lemma follows.
\end{proof}

The following lemma is the main result of this section.

\begin{lemma}\label{lem:Pbound}
If $m\ge 7$, then $P<\cB$. If $m=4$, then $P+0.09\,P'_{\mathrm{out}}<0.52$, and if $m=6$, then $P+0.098\,P'_{\mathrm{out}}<0.745$.
\end{lemma}

\begin{proof}
Throughout the proof we write $W=m+1$, so that $X_{A_1}=W-z$ and $X_{A_2}=W+z$. In each case we apply Lemma~\ref{lem:couple} with $\alpha_{A_1}=A_+/(W-z)$ and $\alpha_{A_2}=A_-/(W+z)$, where $A_+\ge A_->0$ are suitable real numbers, and we put $\bar A=(A_++A_-)/2$, $\tilde A=(A_+-A_-)/2$ and
\[
\Lambda=\bar A\,\bigl(mW+2Wz^2\bigr)+\tilde A\,\bigl((m^2+3m+1)\,z+z^3\bigr)-(W^2-z^2)\,z^2 .
\]
Since $W=m+1$, we have $(m+z)(1+z)(W+z)=mW+(m^2+3m+1)z+2Wz^2+z^3$, and the same identity holds with $-z$ in place of $z$. Therefore the right side of the inequality of Lemma~\ref{lem:couple} equals $\Lambda/(W^2-z^2)$, and that inequality reads
\[
(1-\eps)\,P+\min\{\alpha_{A_1},\alpha_{A_2}\}\,P'_{\mathrm{out}}\ <\ \frac{\Lambda}{W^2-z^2}.
\]
We refer to it as the \emph{basic inequality}. Recall that $0\le z<c$ and $P'_{\mathrm{out}}\ge 0$.

\emph{The case $m=4$.} Here $r=h=2$, $M=2.618$, $c=1.382$, $B=B'=0.618$ and $W=5$. Conditions~(C1) and~(C2) concern only $t=2$, and they read $f_s(2,2)\le\alpha_U(M-1)$ and $f_s(1,2)+f_s(2,2)\le 2\beta_U(M-2)$, where $f_s(1,2)=0$ and $f_s(2,2)\le 1/X_U$ by Lemma~\ref{lem:f}. Hence they hold for $\alpha_U=A/(W-s_U)$ and $\beta_U=E/(W-s_U)$, where $A=1/(M-1)$ and $E=1/(2B)$. Thus $A_+=A_-=A$ and $\tilde A=0$. We have $\eps=AE/(W^2-z^2)<AE/(W^2-c^2)=0.0216\ldots$ and $\min\{\alpha_{A_1},\alpha_{A_2}\}>A/(W+c)=0.0968\ldots$\,. Moreover, $\Lambda-(Am/W)(W^2-z^2)=z^2\bigl(A(2W+m/W)-(W^2-z^2)\bigr)\le 0$, because $W^2-z^2>W^2-c^2=23.09\ldots$ and $A(2W+m/W)=6.67\ldots$\,. Hence the basic inequality gives $(1-\eps)P+0.09\,P'_{\mathrm{out}}<Am/W=0.4944\ldots$, and dividing by $1-\eps>0.978$ we obtain $P+0.09\,P'_{\mathrm{out}}<0.5056<0.52$.

\emph{The case $m=6$.} Here $r=h=3$, $M=4.34$, $c=1.66$, $B=B'=1.34$ and $W=7$. Let $s\in\{z,-z\}$ and $X=W-s$, so that $X<W+c=8.66$. By Lemma~\ref{lem:f}, we have $X\,f_s(3,3)\le 2$, $X\,f_s(2,2)\le 1$ and $X\,f_s(3,2)\le\Phi_X(3,2)=2+(X-1)/(X+1)=3-2/(X+1)<2.8$, while $f_s(2,3)=0$ by definition. Hence condition~(C1) holds if $X\alpha_U\ge 2.8/(M-1)=0.8383\ldots$ and $X\alpha_U\ge 2/(M-2)=0.8547\ldots$, and condition~(C2) holds if $X\beta_U\ge 3.8/(2(M-2))=0.8119\ldots$ and $X\beta_U\ge 2/(2(M-3))=0.7462\ldots$\,. Thus both conditions hold for $\alpha_U=A/(W-s_U)$ and $\beta_U=E/(W-s_U)$, where $A=0.855$ and $E=0.815$. As in the previous case, $\eps<AE/(W^2-c^2)=0.0150\ldots$ and $\min\{\alpha_{A_1},\alpha_{A_2}\}>A/(W+c)=0.0987\ldots$, and $\Lambda\le(Am/W)(W^2-z^2)$, because $W^2-c^2=46.24\ldots$ and $A(2W+m/W)=12.70\ldots$\,. Hence the basic inequality gives $(1-\eps)P+0.098\,P'_{\mathrm{out}}<Am/W=0.7328\ldots$, and dividing by $1-\eps>0.984$ we obtain $P+0.098\,P'_{\mathrm{out}}<0.7448<0.745$.

\emph{The case $7\le m\le 31$.} For a real number $X>1$ and integers $N\ge 0$, $q\ge 1$ and $t\ge 2$, let $\Phi^N_X(q,t)=\Phi_X(q,t)$ if $1\le q-t+1\le N$, and $\Phi^N_X(q,t)=0$ otherwise. We put
\[
A(X,N)=\max_{2\le t\le h}\frac{\Phi^N_X(r,t)+\Phi^N_X(h,t)}{2\,(M+1-t)},\qquad
E(X,N)=\max_{2\le t\le r}\frac{\Phi^N_X(h-1,t)+\Phi^N_X(r,t)}{2\,(M-t)} .
\]
By Lemma~\ref{lem:f}, for $s\in\{z,-z\}$ we have $(W-s)\,f_s(q,t)\le\Phi^N_{X}(q,t)$ for every real number $X\ge W-s$ and every integer $N$ such that $N\ge j$ for all integers $j<c+s$. For the part $A_1$ we have $W-z\le W$, and $q-t+1\le m$ for all $q\le h$ and $t\ge 2$. For the part $A_2$ we have $W+z<W+c$, and every integer $j<c-z$ satisfies $j\le\lceil c\rceil-1$. Therefore conditions~(C1) and~(C2) hold for $\alpha_{A_1}=A_+/(W-z)$, $\alpha_{A_2}=A_-/(W+z)$ and $\beta_U=E/(W-s_U)$, provided that $A_+\ge A(W,m)$, $A_-\ge A\bigl(W+c,\lceil c\rceil-1\bigr)$ and $E\ge E(W+c,m)$.

Let $A_+\ge A_->0$ and $E>0$ be real numbers such that conditions~(C1) and~(C2) hold for these numbers $\alpha_{A_1}$, $\alpha_{A_2}$ and $\beta_U$. Then $\eps=A_+E/(W^2-z^2)$. We put $\cU=W^2-c^2-2W\bar A-\cB$ and $\cV=\tilde A\,(m^2+3m+1+c^2)$, and we suppose that $\cU>0$ and $W^2-c^2>A_+E$. We claim that
\[
\text{if }P\ge\cB,\text{ then}\qquad\cB\,(W^2-A_+E)\ <\ \bar A\,mW+\cV z-\cU z^2 .
\]
We refer to this statement as the \emph{quadratic comparison}. To prove it, suppose that $P\ge\cB$. The basic inequality gives $(1-\eps)\cB<\Lambda/(W^2-z^2)$. We multiply by $W^2-z^2$ and use $\eps\,(W^2-z^2)=A_+E$. This gives
\[
\cB\,(W^2-A_+E)\ <\ \Lambda+\cB z^2=\bar A\,mW+\tilde A\,\bigl((m^2+3m+1)\,z+z^3\bigr)-z^2\bigl(W^2-z^2-2W\bar A-\cB\bigr).
\]
Since $\tilde A\ge 0$ and $0\le z<c$, we have $\tilde Az^3\le\tilde Ac^2z$ and $z^4\le c^2z^2$, and the quadratic comparison follows.

Suppose first that $8\le m\le 31$. We let $A_-$ be the number $A(W+c,\lceil c\rceil-1)$ rounded up to a multiple of $0.001$, we let $A_+$ be the maximum of $A_-$ and of $A(W,m)$ rounded up to a multiple of $0.001$, and we let $E$ be $E(W+c,m)$ rounded up to a multiple of $0.001$. These numbers are given in Table~\ref{tab:coef}. A direct computation shows that $\cU>0$ and $W^2-c^2>A_+E$ for every row of Table~\ref{tab:coef}. Suppose, for a contradiction, that $P\ge\cB$. Since $\cU>0$, the quadratic polynomial $\cV z-\cU z^2$ attains its maximum at $z=x_0$, where $x_0=\cV/(2\,\cU)$. Hence the quadratic comparison gives $\cB<J_0$, where
\[
J_0=\frac{\bar A\,mW+\cV x_0-\cU x_0^2}{W^2-A_+E}.
\]
However, a direct computation shows that, in every row of Table~\ref{tab:coef} with $8\le m\le 31$, this number $J_0$ is at most the entry in the column $J_0$, which is less than the entry in the column $\cB$, which in turn is at most $\cB$. This contradiction proves that $P<\cB$ for $8\le m\le 31$.

\begin{table}[ht]
\centering
\begin{tabular}{@{}rrrrrr@{\qquad\quad}rrrrrr@{}}
\toprule
$m$ & $A_+$ & $A_-$ & $E$ & $J_0$ & $\cB$ & $m$ & $A_+$ & $A_-$ & $E$ & $J_0$ & $\cB$\\
\midrule
$7$ & $0.984$ & $0.646$ & $0.861$ & $0.708$ & $0.711$ & $20$ & $2.622$ & $2.352$ & $2.607$ & $2.414$ & $2.725$\\
$8$ & $1.093$ & $0.935$ & $1.038$ & $0.917$ & $0.937$ & $21$ & $2.750$ & $2.212$ & $2.717$ & $2.434$ & $2.887$\\
$9$ & $1.207$ & $0.633$ & $1.128$ & $0.874$ & $1.108$ & $22$ & $2.866$ & $2.452$ & $2.846$ & $2.601$ & $3.080$\\
$10$ & $1.319$ & $1.000$ & $1.278$ & $1.080$ & $1.285$ & $23$ & $2.988$ & $2.280$ & $2.965$ & $2.612$ & $3.243$\\
$11$ & $1.475$ & $1.300$ & $1.402$ & $1.294$ & $1.364$ & $24$ & $3.100$ & $2.540$ & $3.092$ & $2.780$ & $3.435$\\
$12$ & $1.615$ & $1.521$ & $1.561$ & $1.471$ & $1.506$ & $25$ & $3.221$ & $2.338$ & $3.208$ & $2.788$ & $3.600$\\
$13$ & $1.756$ & $1.419$ & $1.696$ & $1.509$ & $1.617$ & $26$ & $3.319$ & $2.594$ & $3.307$ & $2.941$ & $3.857$\\
$14$ & $1.871$ & $1.662$ & $1.838$ & $1.679$ & $1.795$ & $27$ & $3.433$ & $2.839$ & $3.413$ & $3.104$ & $4.057$\\
$15$ & $1.999$ & $1.496$ & $1.959$ & $1.690$ & $1.916$ & $28$ & $3.559$ & $3.077$ & $3.553$ & $3.275$ & $4.212$\\
$16$ & $2.131$ & $1.776$ & $2.094$ & $1.881$ & $2.083$ & $29$ & $3.689$ & $2.945$ & $3.684$ & $3.308$ & $4.345$\\
$17$ & $2.295$ & $2.056$ & $2.251$ & $2.094$ & $2.135$ & $30$ & $3.814$ & $3.198$ & $3.819$ & $3.481$ & $4.500$\\
$18$ & $2.406$ & $2.250$ & $2.383$ & $2.244$ & $2.332$ & $31$ & $3.949$ & $3.040$ & $3.945$ & $3.515$ & $4.634$\\
$19$ & $2.522$ & $2.146$ & $2.495$ & $2.267$ & $2.498$ &  &  &  &  &  & \\
\bottomrule
\end{tabular}
\caption{The coefficients $A_+$, $A_-$ and $E$ for $7\le m\le 31$, the number $J_0$ rounded up to a multiple of $0.001$, and the number $\cB$ rounded down to a multiple of $0.001$. The row $m=7$ refers to the case $z>0.324$, in which $J_0$ is computed with $x_0=0.324$.}\label{tab:coef}
\end{table}

Suppose now that $m=7$, and suppose, for a contradiction, that $P\ge\cB$. Here $r=3$, $h=4$, $M=5.324$, $c=1.676$, $W=8$ and $\cB=0.7116\ldots$\,. We take $E=0.861$, which is $E(W+c,m)$ rounded up, for both parts. If $z\le 0.324$, then $c+s_U\le 2$ for both parts. Hence $f_{s_U}(q,t)$ can be positive only if $q-t+1=1$, and condition~(C1) holds with $A_+=A_-=A$ for every $A\ge A(W+c,1)$. Since $\Phi_X(q,q)=q-1$ for every $X$, we have $A(W+c,1)=\max\{2/(2(M-2)),\,3/(2(M-3))\}=0.6454\ldots$, and we take $A=0.646$. Then $\cV=0$, and a direct computation gives $\cU>0$ and $W^2-c^2>AE$. The quadratic comparison gives $\cB\,(W^2-AE)<A\,mW$, that is, $\cB<A\,mW/(W^2-AE)=0.5702\ldots$, which is false. If $z>0.324$, then $W-z<7.676$ and $c-z<1.352$. For the part $A_2$ we may again take $A_-=0.646$, and for the part $A_1$ we may take $A_+=0.984$, which is $A(7.676,m)$ rounded up. These are the numbers in the row $m=7$ of Table~\ref{tab:coef}, for which $\cU>0$ and $W^2-c^2>A_+E$. A direct computation gives $\cV/(2\,\cU)=0.1314\ldots<0.324$. Hence the quadratic polynomial $\cV z-\cU z^2$ is decreasing for $z\ge 0.324$, and the quadratic comparison gives $\cB<J_0$, where $J_0$ is defined as above with $x_0=0.324$. This number equals $0.7078\ldots$, which is less than $0.708<0.711<\cB$, a contradiction.

\emph{The case $m\ge 32$.} Here $M=0.85m$ and $c=0.15m$. Since $h\le(m+1)/2$ and $m\ge 32$, we have $B\ge 0.35m-0.5\ge 0.334m$ and $B-1\ge 0.35m-1.5\ge 0.303m$. We verify conditions~(C1) and~(C2) for $\alpha_U=(0.132m+0.45\,s_U)/(W-s_U)$ and $\beta_U=0.21$. Let $U$ be a part, and write $s=s_U$, $X=W-s$ and $y=s/m$. Then $|y|<0.15$ and $X>0.85m$. For a real number $\beta>0$ let $g_\beta(w)=w(1-w)/(2(\beta+w))$. The derivative of $g_\beta$ has the sign of $\beta-2\beta w-w^2$, which is at least $0.4\beta-0.09$ for $0\le w\le 0.3$. Hence $g_\beta$ is increasing on $[0,0.3]$ for $\beta=0.334$ and for $\beta=0.303$. Let $q\le h$ and $t\ge 2$ be integers with $f_s(q,t)>0$. Then $j=q-t+1$ satisfies $1\le j<c+s$, so that $w=j/m$ satisfies $0<w<0.15+y<0.3$, and $X\,f_s(q,t)\le j(m-j)/2$ by Lemma~\ref{lem:f}. If $q\in\{r,h\}$, then $M+1-t=M-q+j\ge B+j\ge(0.334+w)m$, and therefore
\[
\frac{X\,f_s(q,t)}{M+1-t}\ \le\ m\,g_{0.334}(w)\ \le\ m\,\frac{(0.15+y)(0.85-y)}{2\,(0.484+y)}\ \le\ m\,(0.132+0.45y)=X\alpha_U ,
\]
where the last inequality is equivalent to $1.9y^2-0.0004y+0.000276\ge 0$, which holds for all real $y$ because the discriminant of this quadratic polynomial is negative. This proves~(C1). If $q\in\{h-1,r\}$, then $M-t=M-q+j-1\ge B-1+j\ge(0.303+w)m$, and since $X>0.85m$, we obtain
\[
\frac{f_s(q,t)}{M-t}\ \le\ \frac{m\,g_{0.303}(w)}{X}\ <\ \frac{g_{0.303}(0.3)}{0.85}=\frac{0.3\cdot 0.7}{2\cdot 0.603\cdot 0.85}=0.2048\ldots<0.21,
\]
which proves~(C2).

We have $A_+=0.132m+0.45z$ and $A_-=0.132m-0.45z>0$, so that $\bar A=0.132m$ and $\tilde A=0.45z$. Since $\alpha_U<(0.132+0.0675)\,m/(0.85m)<0.235$, we have $\eps<0.235\cdot 0.21<0.05$. Next,
\[
\Lambda-\frac{\bar A\,m}{W}\,(W^2-z^2)=z^2\Bigl(\bar A\Bigl(2W+\frac mW\Bigr)+0.45\,(m^2+3m+1+z^2)-(W^2-z^2)\Bigr)\ \le\ 0 .
\]
Indeed, $\bar A(2W+m/W)<0.132m(2m+3)$ and $0.45(m^2+3m+1+z^2)<0.45(1.0225m^2+3m+1)$, and the sum of these two bounds is less than $0.79m^2$ for $m\ge 32$, while $W^2-z^2>0.9775m^2$. Hence the basic inequality gives $(1-\eps)P<\bar A\,m/W<0.132m$, and so $P<0.132m/0.95<0.139m$. On the other hand, $BB'=(M-m/2)^2-(h-r)^2/4\ge(0.35m)^2-1/4$ and $M-1<0.85m$, so that $\cB>(0.1225m^2-0.25)/(0.85m)>0.14m$. Thus $P<\cB$, which completes the proof of the lemma.
\end{proof}

\section{Excluding a set of endpoints}\label{sec:removal}

In this section we complete the proof of Theorem~\ref{thm:weighted}. We keep the notation of Section~\ref{sec:surplus}, and for a set $S\subseteq V$ we write $S^-=N^-(S)$. We shall count pairs of vertices outside a suitable set $S$. Only the endpoints of the pairs are restricted in this way; all layers and balls are still taken in $D$.

\begin{lemma}\label{lem:removal}
Let $S\subseteq V$, and let $U$ be a part such that $v_U=\mass{S^-\cap U}<1$. Let $x\in U$, and let $i$ be an integer with $1\le i\le h-1$ such that $\mass{L_{2i+1}(x)\setminus S}<1$. Then $Y_i(x)\ge M-(M-1)\,v_U$.
\end{lemma}

\begin{proof}
Write $L_j=L_j(x)$. Let $R=L_{2i}\cap S^-$ and $w=\mass{R}$, so that $w\le v_U<1$, and let $F=B_{2i}(x)\setminus R$. Then $F\cap U'$ is the union of the layers $L_1,L_3,\dots,L_{2i-1}$, and $\mass{F\cap U}=Y_i(x)-w$. The set $F\cap U$ is nonempty, because $\mass{L_2}\ge 1>w$. By Lemma~\ref{lem:blayers}, every vertex of $F\cap U'$ sends mass one into $B_{2i}(x)\cap U$, and hence mass at least $1-w$ into $F$, and every vertex of $L_j$ with $j$ even and $j\le 2i-2$ has all its out-neighbours in $F\cap U'$. Finally, let $y\in L_{2i}\setminus R$. All out-neighbours of $y$ lie in $L_1\cup L_3\cup\dots\cup L_{2i+1}$, and none of them lies in $S$, because $y\notin S^-$. Hence $y$ sends mass at most $\mass{L_{2i+1}\setminus S}<1$ into $L_{2i+1}$, and so $y$ has an out-neighbour in $F\cap U'$. Thus every vertex of $F\cap U$ has an out-neighbour in $F$ that sends mass at least $1-w$ into $F$. By Lemma~\ref{lem:proj} with $\sigma=1-w$, we obtain $Y_i(x)-w\ge M(1-w)$, and therefore $Y_i(x)\ge M-(M-1)w\ge M-(M-1)v_U$.
\end{proof}

\begin{lemma}\label{lem:Psmall}
We have $P\ge\cB$. Consequently, $m\in\{4,6\}$.
\end{lemma}

\begin{proof}
The second assertion follows from the first by Lemma~\ref{lem:Pbound}. Suppose, for a contradiction, that $P<\cB$. For a pair $(q_1,q_2)\in\{(h,r),(r,h)\}$ we put
\[
\Sigma(q_1,q_2)=\int_{A_2}\bigl(C_{q_1}-q_1\bigr)^+\dm+\int_{A_1}\bigl(C_{q_2}-q_2\bigr)^+\dm .
\]
Note that the term with $q_1$ is an integral over $A_2$, and the term with $q_2$ is an integral over $A_1$; this is the form in which these integrals arise in Claim~\ref{clP:thr} below. We have $\Sigma(h,r)+\Sigma(r,h)=2P<2\cB$. We let $(q_1,q_2)=(h,r)$ if $\Sigma(h,r)<\cB$, and $(q_1,q_2)=(r,h)$ otherwise. In both cases $\Sigma(q_1,q_2)<\cB$ and $q_1+q_2=m$. We write $q_{A_1}=q_1$ and $q_{A_2}=q_2$. For a part $U$ and a real number $\tau$ with $q_U\le\tau\le M$, let $S_U(\tau)=\{x\in U:Y_{q_U-1}(x)\ge\tau\}$ and $\psi_U(\tau)=\mass{N^-(S_U(\tau))}$; note that $N^-(S_U(\tau))\subseteq U'$.

\begin{claim}\label{clP:thr}
There are real numbers $\tau_1\in[q_1,M]$ and $\tau_2\in[q_2,M]$ such that
\[
(M-1)\,\psi_{A_2}(\tau_2)\le M-\tau_1\qquad\text{and}\qquad(M-1)\,\psi_{A_1}(\tau_1)\le M-\tau_2 .
\]
\end{claim}

\begin{proof}[Proof of Claim~\ref{clP:thr}]
Let $U$ be a part, let $q_U\le\tau\le M$, and let $y\in N^-(S_U(\tau))$. Then $y\in U'$, and $y$ has an out-neighbour $x\in U$ with $Y_{q_U-1}(x)\ge\tau$. Every vertex of $B_{2q_U-2}(x)\cap U$ is different from $y$ and is reached from $y$ by a walk of length at most $2q_U-1$. Hence $C_{q_U}(y)\ge Y_{q_U-1}(x)\ge\tau$. Thus $\psi_U(\tau)$ is at most the mass of the set of all $y\in U'$ with $C_{q_U}(y)\ge\tau$, and therefore $\int_{q_U}^{M}\psi_U(\tau)\,d\tau\le\int_{U'}\bigl(C_{q_U}-q_U\bigr)^+\dm$. Adding these inequalities for the two parts, we obtain $\int_{q_1}^{M}\psi_{A_1}(\tau)\,d\tau+\int_{q_2}^{M}\psi_{A_2}(\tau)\,d\tau\le\Sigma(q_1,q_2)<\cB$. Consider the rectangle $[q_1,M]\times[q_2,M]$, whose area is $(M-q_1)(M-q_2)=BB'=(M-1)\,\cB$. For a fixed $\tau_2$, the numbers $\tau_1$ with $(M-1)\,\psi_{A_2}(\tau_2)>M-\tau_1$ form an interval of length at most $(M-1)\,\psi_{A_2}(\tau_2)$. Hence the set of the points $(\tau_1,\tau_2)$ of the rectangle that violate the first inequality of the claim has area at most $(M-1)\int_{q_2}^{M}\psi_{A_2}(\tau)\,d\tau$. Similarly, the set of the points that violate the second inequality has area at most $(M-1)\int_{q_1}^{M}\psi_{A_1}(\tau)\,d\tau$. The total area of these two sets is less than $(M-1)\,\cB$, and so some point of the rectangle lies in neither of them.
\end{proof}

We fix $\tau_1$ and $\tau_2$ as in Claim~\ref{clP:thr}, we write $\tau_{A_1}=\tau_1$ and $\tau_{A_2}=\tau_2$, and we put
\[
S=S_{A_1}(\tau_1)\cup S_{A_2}(\tau_2),\qquad u=\mass{S},\qquad v_U=\mass{S^-\cap U},\qquad v=\mass{S^-}=v_{A_1}+v_{A_2}.
\]
Since $S^-\cap A_1=N^-(S_{A_2}(\tau_2))$ and $S^-\cap A_2=N^-(S_{A_1}(\tau_1))$, Claim~\ref{clP:thr} states that $(M-1)\,v_U\le M-\tau_U$ for each part $U$. In particular, since $\tau_1+\tau_2\ge q_1+q_2=m$ and $c>1$, we have $v\le(2M-m)/(M-1)<1$. For a part $U$ and a vertex $x\in U\setminus S$, let $\widehat C(x)=\mass{B_{2q_U-1}(x)\cap(U'\setminus S)}$ be the part of the odd count $C_{q_U}(x)$ that survives the exclusion of $S$; thus $\widehat C(x)$ is the sum of the numbers $\mass{L_{2\ell-1}(x)\setminus S}$ over $1\le\ell\le q_U$. Finally, let $a'=\mass{A_1\setminus S}$, $b'=\mass{A_2\setminus S}$, $n'=a'+b'=n-u$ and $\Lambda'=q_1a'+q_2b'-a'b'$.

\begin{claim}\label{clP:pairs}
\begin{enumerate}[label=\textup{(\alph*)}]
\item Let $U$ be a part and let $x\in U\setminus S$. Then $\mass{L_{2i+1}(x)\setminus S}\ge 1$ for $1\le i\le q_U-1$. Consequently, $\widehat C(x)\ge q_U$ if $x\notin S^-$, and $\widehat C(x)\ge q_U-\min\{u,1\}$ if $x\in S^-$.
\item We have $b'\ge q_1$ and $a'\ge q_2$, so that $m\le n'<2m-u$, and $\Lambda'\le\min\{u,1\}\,v$.
\end{enumerate}
\end{claim}

\begin{proof}[Proof of Claim~\ref{clP:pairs}]
For (a), suppose that $\mass{L_{2i+1}(x)\setminus S}<1$ for some $i$ with $1\le i\le q_U-1$. Since $v_U<1$ and $i\le h-1$, Lemma~\ref{lem:removal} gives $Y_{q_U-1}(x)\ge Y_i(x)\ge M-(M-1)v_U\ge\tau_U$, that is, $x\in S_U(\tau_U)\subseteq S$, a contradiction. Moreover, $L_1(x)=N^+(x)$ has mass one, it is disjoint from $S$ if $x\notin S^-$, and $\mass{L_1(x)\cap S}\le\min\{u,1\}$ in general.

For (b), let $U$ be a part. Since $a_U\ge M>1>v$, some vertex of $U$ lies outside $S^-$, and this vertex sends mass one into $U'\setminus S$. Hence $\mass{U'\setminus S}\ge 1>v$ for each part $U$, and so each part $U$ contains a vertex $x_U$ outside $S\cup S^-$. By (a), $\mass{U'\setminus S}\ge\widehat C(x_U)\ge q_U$. This gives $b'\ge q_1$ and $a'\ge q_2$, hence $n'\ge m$, and $n'=n-u<2m-u$. Since $(2q_1-1)+(2q_2-1)=2m-2<g(D)$, Lemma~\ref{lem:pairs} with the sets $A_1\setminus S$ and $A_2\setminus S$ gives $\int_{A_1\setminus S}\widehat C\dm+\int_{A_2\setminus S}\widehat C\dm\le a'b'$, and by (a) the left side is at least $q_1a'+q_2b'-\min\{u,1\}\,v$.
\end{proof}

We now complete the proof of the lemma. A direct calculation gives the identity $4\Lambda'=n'(2m-n')-(q_1-q_2)^2+(a'-b'+q_1-q_2)^2$. Since $m\le n'<2m-u$, and the function $y\mapsto y(2m-y)$ is decreasing on $[m,2m]$, we have $u<m$ and $n'(2m-n')>u(2m-u)$. Hence $\Lambda'>u(2m-u)/4-(q_1-q_2)^2/4$. Suppose first that $m$ is even. Then $q_1=q_2$, and $2m-u>m\ge 4$, so that $\Lambda'>u(2m-u)/4\ge u$. Since $v<1$, this contradicts Claim~\ref{clP:pairs}(b).

Hence $m$ is odd, and so $m\ge 7$, $h=r+1$ and $(q_1-q_2)^2=1$. If $u\ge 1$, then $\Lambda'>(2m-1)/4-1/4\ge 3$, because $1\le u<m$, while Claim~\ref{clP:pairs}(b) gives $\Lambda'\le v<1$. Hence $u<1$. Let $u_1=\mass{S\cap A_1}$, $u_2=\mass{S\cap A_2}$ and $\delta=m-(a+b)/2$. Then $\delta>0$, $a'=m-\delta+z-u_1$ and $b'=m-\delta-z-u_2$, and expanding $\Lambda'$ we obtain
\[
\Lambda'=z^2+(q_1-q_2)\,z+(q_2-z)\,u_1+(q_1+z)\,u_2-u_1u_2+\delta\,(m-\delta-u).
\]
The last term is positive, because $m-\delta=(a+b)/2\ge M>1>u$. Suppose that $(q_1,q_2)=(h,r)$. Then $q_1-q_2=1$, and since $u_2\ge 0$, $z\ge 0$ and $u_1u_2\le u^2/4$,
\[
\Lambda'\ >\ z^2+z+(r-z)\,u_1+(r+1+z)\,u_2-u_1u_2\ \ge\ z^2+z\,(1-u_1)+ru-\frac{u^2}{4}\ \ge\ u,
\]
where the last step uses $u_1\le u<1$ and $r\ge 3$. This contradicts Claim~\ref{clP:pairs}(b).

Hence $(q_1,q_2)=(r,h)$. By the choice of the pair $(q_1,q_2)$, this means that $\Sigma(h,r)\ge\cB$, that is, $\int_{A_1}(C_{q_1}-q_1)^+\dm+\int_{A_2}(C_{q_2}-q_2)^+\dm\ge\cB$. By Lemma~\ref{lem:pairs}, we have $\int_{A_1}C_{q_1}\dm+\int_{A_2}C_{q_2}\dm\le ab$. Therefore the total deficit $Q^*=\int_{A_1}(q_1-C_{q_1})^+\dm+\int_{A_2}(q_2-C_{q_2})^+\dm$ satisfies
\[
Q^*\ \ge\ \cB+q_1a+q_2b-ab=\cB+\delta\,(m-\delta)-z+z^2\ >\ \cB-\frac14\ >\ 0.45 .
\]
Here the last inequality holds because $\cB\ge 0.711$ for $7\le m\le 31$, by Table~\ref{tab:coef}, and $\cB>0.14m$ for $m\ge 32$, as shown in the proof of Lemma~\ref{lem:Pbound}. On the other hand, let $U$ be a part and let $x\in U$ with $C_{q_U}(x)<q_U$. By Lemma~\ref{lem:odd}(i), we have $Y_{q_U-1}(x)\ge M\ge\tau_U$, so that $x\in S$, and by Lemmas~\ref{lem:odd}(i), \ref{lem:f} and~\ref{lem:param},
\[
q_U-C_{q_U}(x)\ \le\ \frac{q_U(q_U-1)}{2X_U}\ \le\ \frac{h(h-1)}{2(M+1)}\ \le\ \frac{m^2-1}{8\,(0.65m+1)}\ <\ \frac m5 .
\]
Hence $Q^*\le um/5$. In particular $u>0$, and since $v<1$, Claim~\ref{clP:pairs}(b) gives $\Lambda'<u$. Together with $\Lambda'>u(2m-u)/4-1/4$ this yields $1>u\,(2m-u-4)>u\,(2m-5)$. Therefore $Q^*<m/\bigl(5\,(2m-5)\bigr)\le 7/45<0.45$, which contradicts the lower bound for $Q^*$ obtained above.
\end{proof}

\subsection{Girths eight and twelve}\label{sec:eighttwelve}

By Lemma~\ref{lem:Psmall}, we have $m\in\{4,6\}$ and $P\ge\cB$. Then $r=h=m/2$, and we write $q=m/2$. Thus $P(x)=\bigl(C_q(x)-q\bigr)^+$, $Q(x)=\bigl(q-C_q(x)\bigr)^+$ and $P'(x)=\frac12\bigl(\bigl(Y_{q-1}(x)-(q-1)\bigr)^++\bigl(Y_q(x)-q\bigr)^+\bigr)$ for every vertex $x$. In this subsection we exclude the set $S=\{x\in V:C_q(x)<q\}$ of all vertices at which the odd count has a deficit, and we write $u=\mass{S}$, $v=\mass{S^-}$ and $n'=\mass{V\setminus S}=n-u$. For a part $U$ and a vertex $x\in U\setminus S$ we put $\widehat C(x)=\mass{B_{2q-1}(x)\cap(U'\setminus S)}$, and we call the number $\bigl(q-\widehat C(x)\bigr)^+$ the \emph{shortfall} at $x$.

\begin{lemma}\label{lem:common}
\begin{enumerate}[label=\textup{(\roman*)}]
\item Every vertex $y\in S^-$ satisfies $C_q(y)\ge M$. Consequently, the set of all vertices $y$ with $C_q(y)\ge M$ has mass at most $P/B$, and $v\le P/B<1$.
\item We have $2\le n'<2m-u$, and the integral of the shortfall over $V\setminus S$ is at least $n'(2m-n')/4$.
\end{enumerate}
\end{lemma}

\begin{proof}
Let $x\in S$. By Lemma~\ref{lem:odd}(i), $Y_{q-1}(x)\ge M$. If $y$ is an in-neighbour of $x$, then every vertex of $B_{2q-2}(x)$ in the part of $x$ is different from $y$ and is reached from $y$ by a walk of length at most $2q-1$, so that $C_q(y)\ge Y_{q-1}(x)\ge M$. Every vertex $y$ with $C_q(y)\ge M$ satisfies $P(y)\ge M-q=B$, so the mass of the set of these vertices is at most $P/B$, and $P/B<1$ by Lemma~\ref{lem:Pbound}, since $0.52<0.618$ and $0.745<1.34$. This proves~(i). For (ii), each part $U$ has mass at least $M>1>v$, so it contains a vertex outside $S^-$, and this vertex sends mass one into $U'\setminus S$. Hence $a'=\mass{A_1\setminus S}$ and $b'=\mass{A_2\setminus S}$ are at least one, so that $n'\ge 2$, and $n'=n-u<2m-u$. Since $(2q-1)+(2q-1)=2m-2<g(D)$, Lemma~\ref{lem:pairs} with the sets $A_1\setminus S$ and $A_2\setminus S$ gives $\int_{V\setminus S}\widehat C\dm\le a'b'\le n'^2/4$. Hence the integral of the shortfall over $V\setminus S$ is at least $qn'-n'^2/4=n'(2m-n')/4$.
\end{proof}

\begin{lemma}\label{lem:m4}
We have $m\ne 4$.
\end{lemma}

\begin{proof}
Suppose that $m=4$. Then $q=2$, $M=2.618$, $c=1.382$, $B=0.618$ and $\cB=0.2360\ldots$\,. By Lemma~\ref{lem:Pbound}, $P+0.09\,P'_{\mathrm{out}}<0.52$. We first show that $u>1.15$. Let $x\in S$, and let $U$ be the part that contains $x$. By Lemmas~\ref{lem:odd}(i) and~\ref{lem:f}, we have $2-C_2(x)\le f_{s_U}(2,2)\le 1/X_U\le 1/(5-z)$. Hence $Q\le u/(5-z)$. By Lemma~\ref{lem:PQ}, $Q>P+z^2\ge\cB+z^2>0.236+z^2$. Since $5-z>5-c>3.6$, it follows that
\[
u\ >\ (0.236+z^2)(5-z)\ \ge\ 1.18-0.236\,z+3.6\,z^2\ \ge\ 1.18-\frac{0.236^2}{4\cdot 3.6}\ >\ 1.15 .
\]

\begin{claim}\label{cl4:short}
Let $x\in V\setminus S$ be a vertex with $C_2(x)<M$. Then $x$ contributes to $P'_{\mathrm{out}}$, and the shortfall at $x$ is at most $P'(x)/\bigl(6(1-v)\bigr)$.
\end{claim}

\begin{proof}[Proof of Claim~\ref{cl4:short}]
Let $U$ be the part that contains $x$, and write $L_i=L_i(x)$ and $Y_i=Y_i(x)$. Since $x\notin S$, we have $Q(x)=0$, so $x$ contributes to $P'_{\mathrm{out}}$. By Lemma~\ref{lem:common}(i), $x\notin S^-$. Hence $L_1\cap S=\emptyset$ and $\widehat C(x)=1+\mass{L_3\setminus S}$, so the shortfall at $x$ is $\gamma^+$, where $\gamma=1-\mass{L_3\setminus S}$. The layer $L_4$ is not thin, since otherwise Lemma~\ref{lem:thin}(ii) would give $C_2(x)\ge M$. Hence $Y_2-2\ge Y_1-1\ge 0$, and $P'(x)\ge Y_1-1$. Suppose that $\gamma>0$. Let $R=L_2\cap S^-$ and $w=\mass{R}$, so that $w\le v<1$, and let $F=L_1\cup(L_2\setminus R)$. Every vertex of $L_1$ sends mass one into $L_2$, hence mass at least $1-w$ into $L_2\setminus R$. Every vertex $y\in L_2\setminus R$ has all its out-neighbours in $L_1\cup L_3$ and none of them in $S$, so it sends mass at most $\mass{L_3\setminus S}=1-\gamma$ into $L_3$ and mass at least $\gamma$ into $L_1$. By Lemma~\ref{lem:proj} with $\sigma=1-w$, we have $\mass{L_2\setminus R}\ge M(1-w)$. By Lemma~\ref{lem:min}, applied to the weights obtained from $\mu$ by multiplying the weights in $L_1$ by $1/\gamma$ and the weights in $L_2\setminus R$ by $1/(1-w)$, we have $1/\gamma+\mass{L_2\setminus R}/(1-w)\ge 8$. Let $\varrho=(Y_1-1)/(1-w)$. Then $\mass{L_2\setminus R}/(1-w)=(Y_1-w)/(1-w)=1+\varrho$, so the two inequalities read $1+\varrho\ge M$ and $1/\gamma\ge 7-\varrho$. In particular $\varrho\ge M-1>1$. If $\varrho\le 6$, then $\varrho(7-\varrho)\ge 6$, and hence $\gamma\le 1/(7-\varrho)\le\varrho/6$. If $\varrho>6$, then $\gamma\le 1<\varrho/6$. In both cases $\gamma\le\varrho/6=(Y_1-1)/\bigl(6(1-w)\bigr)\le P'(x)/\bigl(6(1-v)\bigr)$.
\end{proof}

We now complete the proof of the lemma. Let $I$ be the integral of the shortfall over $V\setminus S$, and let $t=1-P/B$, so that $t>0$. By Lemma~\ref{lem:common}(i), the vertices $x\in V\setminus S$ with $C_2(x)\ge M$ have total mass at most $P/B$, and the shortfall at each of them is at most $2$. For the remaining vertices of $V\setminus S$ we use Claim~\ref{cl4:short}. Since $v\le P/B$, $P'_{\mathrm{out}}<(0.52-P)/0.09$ and $P=B(1-t)$, we obtain
\[
I\ \le\ \frac{2P}{B}+\frac{P'_{\mathrm{out}}}{6\,(1-v)}\ <\ 2(1-t)+\frac{0.52-B(1-t)}{0.54\,t}\ =\ 2+\frac{B}{0.54}-\Bigl(2t+\frac{B-0.52}{0.54\,t}\Bigr) .
\]
By the inequality between the arithmetic and the geometric mean, the expression in brackets is at least $2\sqrt{2(B-0.52)/0.54}$, which exceeds $1.2$ because $2(B-0.52)/0.54=0.196/0.54>0.36$. Hence $I<0.8+B/0.54<1.95$. On the other hand, Lemma~\ref{lem:common}(ii) gives $I\ge n'(8-n')/4$ and $2\le n'<8-u<6.85$. The function $y\mapsto y(8-y)/4$ is concave, and its values at $y=2$ and at $y=6.85$ are $3$ and $1.969375$. Hence $I>1.95$, a contradiction.
\end{proof}

\begin{lemma}\label{lem:m6b}
We have $m\ne 6$.
\end{lemma}

\begin{proof}
Suppose that $m=6$. Then $q=3$, $M=4.34$, $c=1.66$, $B=1.34$ and $\cB=0.5376\ldots$\,. By Lemma~\ref{lem:Pbound}, $P+0.098\,P'_{\mathrm{out}}<0.745$. We first show that $u>4/3$. Let $x\in S$, and let $U$ be the part that contains $x$. By Lemma~\ref{lem:odd}(i), $3-C_3(x)\le f_{s_U}(3,t)$ for some $t\in\{2,3\}$, and $X_U\,f_{s_U}(3,t)<2.8$ in both cases, as shown in the proof of Lemma~\ref{lem:Pbound}. Since $X_U\ge 7-z$, it follows that $Q\le 2.8\,u/(7-z)$. By Lemma~\ref{lem:PQ}, $Q>P+z^2\ge\cB+z^2>0.537+z^2$. Since $7-z>7-c>5$, we obtain
\[
2.8\,u\ >\ (0.537+z^2)(7-z)\ \ge\ 3.759-0.537\,z+5\,z^2\ \ge\ 3.759-\frac{0.537^2}{20}\ >\ 3.74\ >\ 2.8\cdot\frac43 .
\]
Hence $u>4/3$, and $2\le n'<12-u<32/3$ by Lemma~\ref{lem:common}(ii). The function $y\mapsto y(12-y)/4$ is concave, and its values at $y=2$ and $y=32/3$ are $5$ and $32/9$. Hence $n'(12-n')/4>32/9$.

Let $\tau_*=M-(M-1)P/B$. Since $\cB=B^2/(M-1)$, we have $\tau_*=M-B=3$ if $P=\cB$. Since $\cB\le P<0.745$, it follows that $2.48<\tau_*\le 3$.

\begin{claim}\label{cl6:short}
Let $x\in V\setminus S$ be a vertex with $C_3(x)<M$. Then $x$ contributes to $P'_{\mathrm{out}}$, and the shortfall at $x$ is at most $P'(x)/(\tau_*-2)$.
\end{claim}

\begin{proof}[Proof of Claim~\ref{cl6:short}]
Let $U$ be the part that contains $x$, and write $L_i=L_i(x)$ and $Y_i=Y_i(x)$. As in the proof of Lemma~\ref{lem:m4}, the vertex $x$ contributes to $P'_{\mathrm{out}}$, and $x\notin S^-$. Hence $\widehat C(x)=1+\mass{L_3\setminus S}+\mass{L_5\setminus S}$, and the shortfall at $x$ is at most the number $\ell$ of indices $i\in\{1,2\}$ with $\mass{L_{2i+1}\setminus S}<1$. The layers $L_4$ and $L_6$ are not thin, since otherwise Lemma~\ref{lem:thin}(ii) would give $C_3(x)\ge M$. Hence $Y_2\ge Y_1+1$ and $Y_3\ge Y_2+1$, and therefore $P'(x)\ge Y_2-2$. By Lemma~\ref{lem:common}(i), $\mass{S^-\cap U}\le v\le P/B<1$. Hence Lemma~\ref{lem:removal} shows that $Y_i\ge M-(M-1)P/B=\tau_*$ for every $i\in\{1,2\}$ with $\mass{L_{2i+1}\setminus S}<1$. If $\ell=1$, then $Y_2\ge\tau_*$, so $P'(x)\ge\tau_*-2$. If $\ell=2$, then $Y_1\ge\tau_*$ and $Y_2\ge\tau_*+1$, so $P'(x)\ge\tau_*-1\ge 2\,(\tau_*-2)$, because $\tau_*\le 3$. In all cases $\ell\le P'(x)/(\tau_*-2)$.
\end{proof}

We now complete the proof of the lemma. A vertex $x\in V\setminus S$ with $C_3(x)\ge M$ has shortfall at most $3$, and by Lemma~\ref{lem:common}(i) the mass of the set of these vertices is at most $P/B$. For the other vertices of $V\setminus S$ we use Claim~\ref{cl6:short}. Together with Lemma~\ref{lem:common}(ii) and $P'_{\mathrm{out}}<(0.745-P)/0.098$, this gives
\[
\frac{n'(12-n')}{4}\ \le\ \frac{3P}{B}+\frac{P'_{\mathrm{out}}}{\tau_*-2}\ <\ \varphi(P),\qquad\text{where }\varphi(y)=\frac{3y}{B}+\frac{0.745-y}{0.098\,\bigl(M-2-(M-1)\,y/B\bigr)} .
\]
For $\cB\le y<0.745$ we have $0<M-2-(M-1)\,y/B\le 1$, and hence
\[
\varphi'(y)=\frac3B-\frac{2.34-0.745\,(M-1)/B}{0.098\,\bigl(M-2-(M-1)\,y/B\bigr)^2}\ \le\ 2.2389-4.92\ <\ 0,
\]
because $3/B=2.2388\ldots$ and $\bigl(2.34-0.745\,(M-1)/B\bigr)/0.098=4.929\ldots$\,. Hence $\varphi$ is decreasing on $[\cB,0.745)$, and
\[
\varphi(P)\ \le\ \varphi(\cB)=\frac{3B}{M-1}+\frac{0.745-\cB}{0.098}=3.3198\ldots\ <\ \frac{32}{9},
\]
which contradicts the lower bound for $n'(12-n')/4$ obtained above.
\end{proof}

\begin{proof}[Proof of Theorem~\ref{thm:weighted}]
The integer $m$ fixed at the beginning of Section~\ref{sec:setup} satisfies $m\ge 4$ by Lemma~\ref{lem:small}, and $m\in\{4,6\}$ by Lemma~\ref{lem:Psmall}. This contradicts Lemmas~\ref{lem:m4} and~\ref{lem:m6b}. Hence Theorem~\ref{thm:weighted} holds for every $m\ge 1$.
\end{proof}

\section*{Declaration of generative AI use}
AI tools were used to assist in discussing proof strategies, checking proofs, and polishing the exposition of this paper. The authors have carefully reviewed all outputs from these tools and take full responsibility for the mathematical content of the manuscript.

\end{document}